\documentclass[11pt]{article}
\usepackage{amsfonts,amssymb,amsmath,mathrsfs,amsthm}
\usepackage{color}
\usepackage[colorlinks, linkcolor=blue, citecolor=blue]{hyperref}
\usepackage{graphicx}
\usepackage[T1]{fontenc}
\usepackage{hyperref}
\usepackage{caption}

\hypersetup{
    colorlinks=true,
    linkcolor=blue,
    filecolor=blue,
    urlcolor=blue,
    citecolor=blue
}

\allowdisplaybreaks[4]

\allowdisplaybreaks

\newtheorem{con0}{Theorem}[section]
\newtheorem{thm0}{Theorem}[section]
\newtheorem{exa0}{Theorem}[section]
\newtheorem{con1}[con0]{Condition}
\newtheorem{lem1}[thm0]{Lemma}
\newtheorem{thm1}[thm0]{Theorem}
\newtheorem{cor1}[thm0]{Corollary}
\newtheorem{pro1}[thm0]{Proposition}
\newtheorem{rem1}[thm0]{Remark}
\newtheorem{ass1}[thm0]{Assumption}
\theoremstyle{definition}
\newtheorem{def1}[thm0]{Definition}
\newtheorem{exa1}[exa0]{Example}

\def\benumerate{\begin{enumerate}}\def\eenumerate{\end{enumerate}}
\def\bitemize{\begin{itemize}}\def\eitemize{\end{itemize}}\def\itm{\item}

\def\beqlb{\begin{eqnarray}}\def\eeqlb{\end{eqnarray}}
\def\beqnn{\begin{eqnarray*}}\def\eeqnn{\end{eqnarray*}}
\def\beqa{\begin{equation}}\def\eeqa{\end{equation}}
\def\beqaa{\begin{equation*}}\def\eeqaa{\end{equation*}}

\def\eqref#1{{\rm(\ref{#1})}}

\def\ar{\!\!\!&}

\def\bproof{\begin{proof}~}\def\eproof{\qed\end{proof}}
\def\qed{\hfill$\square$\smallskip}

\begin{document}
\noindent{\bf\LARGE The parameter asymptotics and subcritical invariant}

\medskip

\noindent{\bf\LARGE  curves for the generalized Derrida-Retaux model}

\bigskip

\noindent{Yucheng Lyu}

\medskip{\small

\noindent{\it Laboratory of Mathematics and Complex Systems, School of Mathematical Sciences,}

\noindent{\it Beijing Normal University, Beijing 100875, China}

\noindent{Emails: \tt lyuyc@mail.bnu.edu.cn}

\bigskip

\noindent\textbf{Abstract:} 
We study the generalized Derrida-Retaux model on a Galton-Watson tree with a geometric offspring distribution. 
The model is defined by recursions,
which preserve the classes of linear fractional distributions and continuous linear fractional distributions.
We provide large time asymptotic expansions for the key parameters of those distributions in the supercritical, 
critical and subcritical regimes, recovering and extending the results of Li and Zhang (2025, \emph{J. Stat. Phys.}). 
From the expansions, 
we derive the critical asymptotics of the sustainability probability, 
the conditional limit law, 
first moment and the generating function or Laplace transform. 
A characterization of the invariant curves in the subcritical regime is given in terms of an involution-type equation, 
together with the asymptotic expansions of the curves at their endpoints, 
which extends the recent work of Alsmeyer, Hu and Mallein (arXiv:2502.02991). 
\bigskip

 
\smallskip


}

\medskip
\noindent\textbf{Statement on AI usage.}
ChatGPT assisted the author with numerical checks
and the verification of mathematical arguments.
The author has carefully reviewed the manuscript
and takes full responsibility for its content.

\bigskip


\section{Introduction}

\setcounter{equation}{0}
The \emph{Derrida-Retaux model}, often referred to as the \emph{DR model}, 
is a discrete-time max-type recursive model defined on a binary tree. 
The model was introduced by Derrida and Retaux~\cite{DeR14} 
and served as a toy model for studying the depinning transition 
in the strong disorder limit.

We consider the \emph{generalized DR model} defined on a Galton-Watson tree.
The model is described as follows.
Let $\nu_0$ be a given probability distribution on $\mathbb{R}_+:=[0,\infty)$.
Let \(\eta\) be an integrable random variable taking values in \(\{1,2,\dots\}\) 
with \(\mathbb{E}\eta>1\), 
and let \(Z\) be a random variable, independent of $\eta$, such that 
\beqlb\label{CZ}
P(Z>0)=1, \quad \mathbb{E}[(\log Z)_+]<\infty.
\eeqlb  
where \(x_+:=\max\{0,x\}\). 
For \(n\in\mathbb{N}\), 
let \((X_n^{(k)})_{k\geq1}\) be i.i.d.~random variables with common law \(\nu_n\), 
independent of \((\eta, Z)\).  
Then \(\nu_{n+1}\) is the distribution of the random variable
\beqlb\label{DRG}
X_{n+1}=\left(\sum_{k=1}^{\eta}X_{n}^{(k)}-Z\right)_+ .
\eeqlb
Here $\eta$ represents the offspring number at the $n$-th level of the Galton-Watson tree.
We refer to \((\nu_n)_{n\ge0}\) as the generalized DR model. 

Assume $\mathbb E(X_0)<\infty$. The \emph{free energy} of the model starting from $\nu_0$
is defined by
\beqlb\label{FREEENERGY}
F(\nu_0) := \lim_{n \to \infty} (\mathbb{E}\eta)^{-n} \int x \,\nu_n (dx) = \lim_{n \to \infty} (\mathbb{E}\eta)^{-n} \,\mathbb{E}(X_n) \in [0, \infty).
\eeqlb
The existence of the above limit follows directly from the fact that 
$\mathbb{E}(X_{n+1})\leq\mathbb{E}\eta\cdot\mathbb{E}(X_n)$.

We consider the initial distribution of the following form
\(
\nu_0=(1-p)\delta_0+p\nu,
\)
where $p\in[0,1]$ and $\nu$ is a probability distribution on $(0,\infty)$
with finite first moment.
We define the critical point of the system as
\[
p_c:=\inf\{p\in[0,1]:F((1-p)\delta_0+p\nu)>0\},\quad \inf\varnothing=+\infty.
\]
The DR model is said to be \emph{supercritical} if $p>p_c$ and \emph{subcritical} if $p<p_c$. 
In the former case $F(\nu_0)>0$, in the latter $F(\nu_0)=0$. 
The system is said to be \emph{critical} if $p=p_c$.
The critical case lies at the boundary between these two regimes, 
and this boundary forms the critical manifold in a suitable parameter space.

For $0<p_c<1$, the \emph{DR conjecture} of Derrida and Retaux~\cite{DeR14}
predicts that, for some $C(\nu)>0$,
\[
 F((1-p)\delta_0+p\nu)
 =\exp\{-(C(\nu)+o(1))(p-p_c)^{-1/2}\},\quad p\downarrow p_c.
\]
On the subcritical side, the \emph{dual DR conjecture} of Chen, Hu and Shi~\cite{CHS_dual}
predicts that the exponential decay rate of $\mathbb E(X_n)$ is of order
$(p_c-p)^{1/2}$ as $p\uparrow p_c$.
Alsmeyer, Hu and Mallein~\cite{AHM25+} proved the DR conjecture
for the geometric offspring models considered below.

The special case \(Z = 1\) of the generalized DR model \eqref{DRG} appeared in various contexts: as a spin-glass model by Collet et al.~\cite{CEGM84b}, as a parking scheme by Curien and H\'enard~\cite{CuH22} and Goldschmidt and Przykucki~\cite{GoP19}, and as an iteration of random variables by Li and Rogers~\cite{LiR99}.  
It also fits into the framework of max-type recursive models discussed by Aldous and Bandyopadhyay~\cite{AiB05}.

Now let us consider the special case where the random variable \(\eta\) takes the value of a positive integer $m$.
In this case, much significant progress was obtained.
For \(m\geq 2\), a weaker form of the \emph{DR conjecture} was proved in~\cite{CDDHS21}.  
For $Z=1$ and $\nu$ supported on the positive integers, Chen~\cite[Theorem~1.1]{Che26}
proved that $p\mapsto F((1-p)\delta_0+p\nu)$ is infinitely differentiable
provided that $\sum_{k\geq1}s^k\nu(\{k\})<\infty$ for every $1<s<m$.
When $0<p_c<1$, the phase transition is therefore of infinite order.

The long-time asymptotic behavior of the DR model is of considerable interest. 
Chen et al.~\cite{CDHLS19} proposed the following conjectures on the sustainability probability, conditional probability, and moment generating function of the model. 
Derrida and Shi~\cite{DS20} also discussed these conjectures in their work. 

\medskip\noindent\textbf{Conjectures} (Chen et al.~\cite{CDHLS19}).
Suppose $Z=1$, $\eta=m\geq2$ is deterministic and $X_0$ is a nonconstant
nonnegative integer-valued random variable satisfying the criticality condition
\[
 (m-1)\mathbb E(X_0m^{X_0})=\mathbb E(m^{X_0})<\infty.
\]
Then, as $n\to\infty$,
\begin{flalign*}
\text{(1)} &\quad \mathbb{P}(X_n\neq 0) = \frac{4}{(m-1)^2}\cdot\frac{1}{n^2} + o\Big(\frac{1}{n^2}\Big); &\\
\text{(2)} &\quad \mathbb{P}(X_n= k\mid X_n\neq 0)\to \frac{m-1}{m^k}, \quad k=1,2,\dots; &\\
\text{(3)} &\quad \mathbb{E}(X_n) = \frac{4m}{(m-1)^3}\cdot\frac{1}{n^2} + o\Big(\frac{1}{n^2}\Big); &\\
\text{(4.1)} &\quad \mathbb{E}(s^{X_n})-1 = \frac{4m(s-1)}{(m-1)^2(m-s)}\cdot\frac{1}{n^2} + o\Big(\frac{1}{n^2}\Big), \quad s\in(0,m); &\\
\text{(4.2)} &\quad \mathbb{E}(m^{X_n})-1 = \frac{2}{(m-1)}\cdot\frac{1}{n} + o\Big(\frac{1}{n}\Big). &
\end{flalign*}

Under the above assumptions, suppose further that
$\mathbb P(X_0\geq2)>0$ and
$\mathbb E[(m+\delta)^{X_0}]<\infty$ for some $\delta>0$.
Chen, Hu and Shi~\cite[Theorem~1.2]{CHS22} proved that both
$\mathbb P(X_n\geq1)$ and $\mathbb E(X_n)$ decay as $n^{-2+o(1)}$.
More recently, A\"{\i}d\'ekon et al.~\cite[Theorem~1.3]{ACHS26+}
proved that $\mathbb P(X_n\geq1)\asymp n^{-2}$
under the same assumptions.

In the present work, we focus on the case where \(\eta\) follows a geometric distribution with parameter \(\theta \), denoted by \(\mathcal{G}(\theta )\). 
This special case of \eqref{DRG} was studied by Alsmeyer et al.~\cite{AHM25+} and Li and Zhang~\cite{LiZhexp,LiZh24+,LZAB}.
In this context, two families of initial distributions $\nu_0$ are of particular interest:

(1) \emph{Geometric-type distributions}, which are mixtures of the Dirac measure at $0$ and a geometric distribution,

(2) \emph{Exponential-type distributions}, which are mixtures of the Dirac measure at $0$ and an exponential distribution on $\mathbb{R}_+$.

Throughout the paper, we assume in addition that $Z$ is integer-valued
when considering geometric-type initial distributions.
Under these assumptions, Alsmeyer et al.~\cite{AHM25+} showed that
a reparametrization reduces both families to the same two-dimensional recursion.
\beqlb\label{recursion}
(u_0,v_0)\in(0,\infty)\times (a,\infty), \quad \begin{pmatrix} 
        u_{n+1} \\ 
        v_{n+1} 
    \end{pmatrix} = 
    \begin{pmatrix} 
        u_n \Psi(v_{n+1}) \\ 
        u_n + v_n 
    \end{pmatrix},
\eeqlb
where \(\Psi:I=(a,\infty)\to(0,\infty)\) is a function determined by the distribution of \(Z\) and the parameter \(\theta\) of the geometric offspring distribution. 
Its domain is a half-line, 
and the left endpoint \(a:=a(\theta, Z)<0\) is determined by \(\theta\) and \(Z\). 
Moreover, \(\Psi\) satisfies the following assumptions:
\begin{equation}\label{assumption_A}
\Psi \text{ is a bounded, non-decreasing } C^2 \text{ function with } \Psi(0)=\Psi'(0)=1.
\end{equation}
In particular, for \(v\in I\), \( \Psi(v)>1 \) for $v>0$, and $0<\Psi(v)<1$ for $v<0$.
In the concrete models, 
\(u_n\) is proportional to the unconditional expectation \(\mathbb{E}(X_n)\), 
while \(v_n\) is an affine function of the conditional expectation \(\mathbb{E}(X_n \mid X_n > 0)\).

Alsmeyer et al.~\cite{AHM25+} characterized the critical curve through
an involution-type equation. Although their results are stated for $\Psi$
defined on $\mathbb R$, they also apply on $I$. Indeed, every orbit remains
in $[v_0,\infty)$, and the construction of the critical curve
in~\cite[Proposition~4.1]{AHM25+} is local.
In particular, there is a unique continuous function $h$ on $I$ satisfying
$0\leq h(x)\leq(-x)_+$ for $x\in I$, $h(x)>0$ for $a<x<0$, and
\begin{equation}\label{i-t equ}
h(x+h(x))=\Psi(x+h(x))h(x),\quad x\in(a,0].
\end{equation}
Moreover, $h$ is non-increasing and satisfies
\begin{equation}\label{hx2}
h(x)\sim\frac{x^2}{2},\quad x\uparrow0.
\end{equation}

Using this function $h$, the region $(u_0,v_0)\in(0,\infty)\times(a,\infty)$ is partitioned into three distinct regimes, corresponding respectively to the supercritical, critical and subcritical regimes:
\[\mathcal{P}  = \{(u_0,v_0) : u_0 > h(v_0)\}, \quad \mathcal{C}= \{(u_0,v_0) : u_0 = h(v_0)\},\quad \mathcal{U} = \{(u_0,v_0) : u_0 < h(v_0)\}.
\]  
Alsmeyer et al.~\cite[Lemma 3.1]{AHM25+} proved that the limits $u_\infty := \lim_{n\to\infty} u_n$ and $v_\infty := \lim_{n\to\infty} v_n$  always exist.  
Moreover, the limit behavior of parameters falls into exactly the following three cases, 
which correspond to the three regions delineated by the critical curve $h$:  
\begin{equation}\label{PCU}
\begin{array}{l}
\text{(1)}\quad (u_0,v_0)\in\mathcal{P} \Longleftrightarrow u_\infty = \infty,\; v_\infty = \infty,\\
\text{(2)}\quad (u_0,v_0)\in\mathcal{C} \Longleftrightarrow u_\infty = 0,\;   v_\infty = 0,\\
\text{(3)}\quad (u_0,v_0)\in\mathcal{U} \Longleftrightarrow u_\infty = 0,\;   v_\infty < 0.
\end{array}
\end{equation}

Under the current framework, the free energy depends solely on the initial parameters $(u_0, v_0)$ and can be redefined as
\beqlb\label{F-E}
F(u_0,v_0) := \lim_{n\to\infty}\frac{u_n}{\Psi(\infty)^n}\in [0,\infty).
\eeqlb
Since $\Psi$ is non-decreasing, we have 
\[
\frac{u_{n+1}}{\Psi(\infty)^{n+1}} = \frac{u_n}{\Psi(\infty)^n} \cdot \frac{\Psi(v_{n+1})}{\Psi(\infty)} \leq \frac{u_n}{\Psi(\infty)^n},
\]
so the limit~\eqref{F-E} exists.
We show later that, for the initial distributions of geometric-type or exponential-type 
introduced above, $F(u_0,v_0)$ differs from the free energy $F(\nu_0)$ 
defined by~\eqref{FREEENERGY} only by a constant factor; see Proposition~\ref{F}.

As pointed out by Alsmeyer et al.~\cite[Proof of Theorem 2.6]{AHM25+}, Condition~\eqref{CZ} implies 
\beqlb\label{assumption_B}
    \sum_{i=1}^{\infty}(\Psi(\infty)-\Psi(\kappa ^i))<\infty,\quad\forall \kappa >1.
\eeqlb
Then, by~\cite[Proposition 1.2]{AHM25+}, we have $F(u_0,v_0)>0$ if and only if $(u_0,v_0)\in\mathcal P$. 

The following theorem provides a second-order asymptotic expansion of the sequences \((u_n,v_n)\) as \(n\to\infty\).
\begin{thm1}\label{AB}
    Under assumption~\eqref{assumption_A}, the following properties hold.
    
\itm[{\rm(1)}] {\rm(Supercritical case)}
    Assume also that~\eqref{assumption_B} holds and let $(u_0,v_0)\in\mathcal P$.
    Then $F(u_0,v_0)>0$ and, as $n\to\infty$, 
    \beqnn
      \left\{\begin{aligned}
       u_n&=F(u_0,v_0)\Psi(\infty)^n+o\left(\Psi(\infty)^n\right), \cr
       v_n&=\frac{F(u_0,v_0)}{\Psi(\infty)-1}\Psi(\infty)^n+o\left(\Psi(\infty)^n\right).
      \end{aligned}\right.
     \eeqnn
    Moreover, if
    \[ 
    \sum_{n=0}^{\infty}P_n=\infty,
    \]
    where
     \[
    P_n:=\Psi(\infty)^n\sum_{i=n+1}^{\infty}\left(\frac{\Psi(\infty)}{\Psi(v_i)}-1\right),
    \]
    then as $n\to\infty$,
    \beqnn
      \left\{\begin{aligned}
       u_n&=F(u_0,v_0)\Psi(\infty)^n+F(u_0,v_0)P_n+o\left(P_n\right), \cr
       v_n&=\frac{F(u_0,v_0)}{\Psi(\infty)-1}\Psi(\infty)^n+F(u_0,v_0)\sum_{i=0}^{n-1}P_i+o\left(\sum_{i=0}^{n-1}P_i\right).
      \end{aligned}\right.
     \eeqnn

\itm[{\rm(2)}] {\rm(Subcritical case)} 
    Assume $(u_0,v_0)\in\mathcal{U}$. Then $F(u_0,v_0)=0$. Moreover, the limit
    \[
    S_{v_\infty}:=\lim_{n\to\infty}\frac{u_n}{\Psi(v_\infty)^n}
    \]
    exists in $(0,\infty)$. The notation $S_{v_\infty}$ suppresses the dependence
    on the initial point $(u_0,v_0)$. As $n\to\infty$,
    \beqnn
    \left\{\begin{aligned}
     u_n&=S_{v_\infty}\Psi(v_\infty)^n+S_{v_\infty}Q_n+o\left(Q_n\right), \cr
     v_n&=v_\infty-\frac{S_{v_\infty}}{1-\Psi(v_\infty)}\Psi(v_\infty)^n-S_{v_\infty}\sum_{i=n}^{\infty}Q_i+o\left(\sum_{i=n}^{\infty}Q_i\right),
    \end{aligned}\right.
    \eeqnn
    where
    \[
    Q_n:=\Psi(v_\infty)^n\sum_{i=n+1}^{\infty}\left(\frac{\Psi(v_\infty)}{\Psi(v_i)}-1\right).
    \]
    
\itm[{\rm(3)}] {\rm(Critical case)} 
    Assume $(u_0,v_0)\in\mathcal{C}$. Then $F(u_0,v_0)=0$ and, as \(n\to\infty\),
    \beqnn
    \left\{\begin{aligned}
    u_n&=\frac{2}{n^2}+\frac{8(\Psi''(0)-1)}{3}\frac{\log n}{n^3}+o\left(\frac{\log n}{n^3}\right), \cr
    v_n&=-\frac{2}{n}-\frac{4(\Psi''(0)-1)}{3}\frac{\log n}{n^2}+o\left(\frac{\log n}{n^2}\right).
   \end{aligned}\right.
    \eeqnn
    
\end{thm1}

We now group subcritical orbits according to their common limit $v_\infty$.
By Theorem~\ref{AB}-(2), each such orbit satisfies
\(
\lim_{n\to\infty}u_n/(v_\infty-v_n)=1-\Psi(v_\infty).
\)
We show that the initial points of all orbits with the same limit
form an invariant curve.

\begin{def1}\label{def:invariant-curve}
    A continuous function \( \varphi  : I \to [0, \infty) \) is called an \emph{invariant curve} for the dynamical system~\eqref{recursion} if for any initial condition satisfying \( u_0 = \varphi (v_0) \), the subsequent iterates satisfy
    \[
        u_n = \varphi (v_n) \quad \text{for all } n \in\mathbb{N}.
    \]
\end{def1}

The critical curve $h$ is itself an invariant curve. 

The next two theorems characterize the subcritical invariant curves
and give their second-order expansions at their endpoints.

\begin{thm1}\label{sub AC}
    The following properties hold for the subcritical regime:
    \itm[{\rm(1)}] Under assumption \eqref{assumption_A}, 
    for every \( v \in (a,0) \), 
    there is a unique continuous function $h_v$ on $(a,\infty)$ satisfying \( 0 \le h_v(x) \le (v - x)_+ \) and \(h_v(x)>0\) for every \(a<x<v\), and solving the functional equation
        \begin{equation}\label{sub-AC equ}
            h_v\left(x + h_v(x)\right) = \Psi\left(x + h_v(x)\right) \, h_v(x), \quad  x \in (a, v].
        \end{equation}
         Moreover, \( h_v \) is non-increasing and Lipschitz continuous.
    \itm[{\rm(2)}] Let \((u_n, v_n)_{n \ge 0}\) be a solution to \eqref{recursion} with \((u_0, v_0) \in \mathcal{U}\), and let \(v_\infty = \lim_{n\to\infty} v_n\).  
        Then 
        \[
        u_n = h_{v_\infty}(v_n) \quad \text{for all } n \in\mathbb{N}.
        \]
    \itm[{\rm(3)}] The subcritical region \( \mathcal{U} \) consists exactly of the graphs of all subcritical invariant curves; that is,
       \[
    \mathcal{U} = \{ (h_v(x),x) : a<v<0,\ a<x<v \}.
       \]
\end{thm1}

\begin{thm1}\label{thm:subcrit-asymptotics}
    For each \( v \in (a,0) \), let \( h_v \) be the subcritical invariant curve given by Theorem~\ref{sub AC}. 
    Then the function \( h_v \) admits the following asymptotic expansion:
    \begin{equation}\label{sub-AC exp}
        h_v(x) = (1 - \Psi(v))(v - x) + \frac{\Psi(v)\,\Psi'(v)}{\Psi(v) + 1}\,(v - x)^2+o((v - x)^2), \quad x \uparrow v.
    \end{equation}
\end{thm1}

We illustrate the reparametrization of Alsmeyer et al.~\cite{AHM25+}
for $Z=1$. In both examples, $p_n=\mathbb P(X_n=0)$.
In particular, $p_0=1-p$ in the parametrization $\nu_0=(1-p)\delta_0+p\nu$.

\begin{exa1}\label{ex:geo}
Let $\theta=m^{-1}$ with $m>1$. If $\nu_0=G(r_0,p_0)$ with
$(r_0,p_0)\in(0,1)^2$, then $\nu_n=G(r_n,p_n)$~\cite[Theorem~1.1]{LZAB},
where
\[
 \nu_n(k)=(1-p_n)r_n(1-r_n)^{k-1},\quad k\geq1.
\]
The variables
\begin{equation}\label{pr-to-uv}
 u_n=\frac{(m-1)^3(1-p_n)}{mr_n},\quad v_n=\frac{(m-1)^2}{mr_n}-m+1
\end{equation}
satisfy~\eqref{recursion} with $\Psi(x)=(mx+m-1)/(x+m-1)$ and $a=m^{-1}-1$.
\end{exa1}

\begin{exa1}\label{ex:exp}
Let $\theta=e^{-\alpha}$ with $\alpha>0$. If $\nu_0=E(\lambda_0,p_0)$ with
$(\lambda_0,p_0)\in(0,\infty)\times(0,1)$, then
$\nu_n=E(\lambda_n,p_n)$~\cite[Theorem~1.1]{LiZhexp}, where
\[
 \nu_n(\mathrm{d}x)=p_n\delta_0(\mathrm{d}x)
 +(1-p_n)\lambda_n e^{-\lambda_n x}\,\mathrm{d}x,\quad x\geq0.
\]
The variables
\begin{equation}\label{lr-uv}
 u_n=\alpha^2(e^\alpha-1)\frac{1-p_n}{\lambda_n},\quad
 v_n=\frac{\alpha^2}{\lambda_n}-\alpha
\end{equation}
satisfy~\eqref{recursion} with $\Psi(x)=\exp\{\alpha-\alpha^2/(x+\alpha)\}$
and $a=-\alpha$.
\end{exa1}

In both examples, fixing the conditional law of $X_0$ given $X_0>0$
fixes $v_0$, while $u_0$ is proportional to $1-p_0$.
Thus varying $p_0$ moves the initial point along a vertical line
with $v$ on the horizontal axis and $u$ on the vertical axis.

\begin{figure}[htbp]
    \centering
    \includegraphics[width=0.9\textwidth]{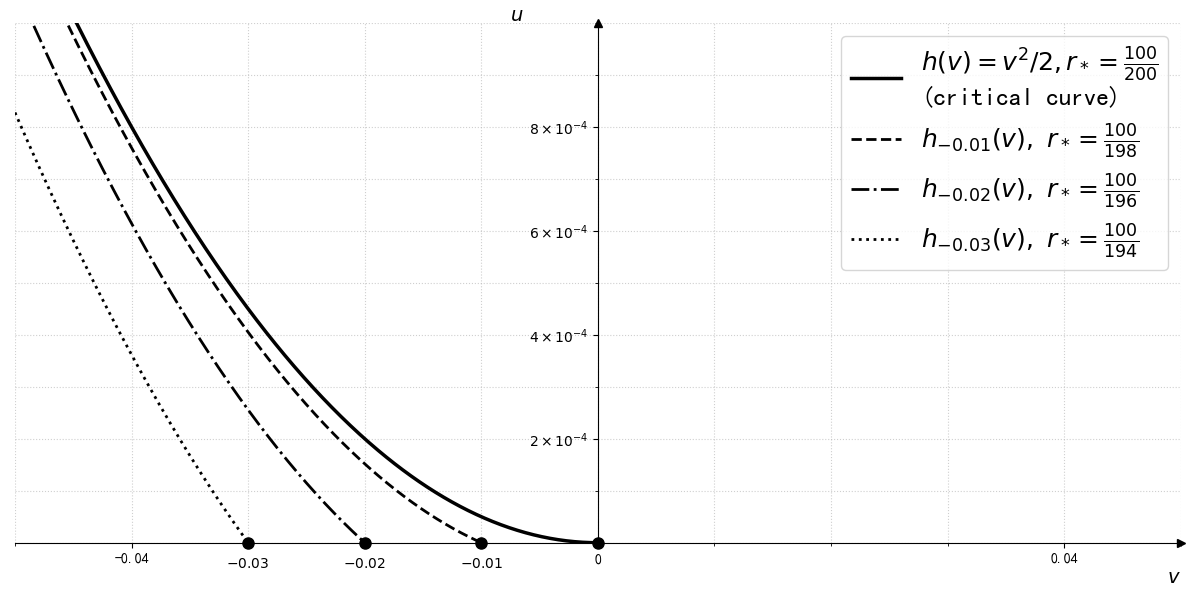}
    \caption*{FIGURE. Invariant curves near the origin in Example~\ref{ex:geo}
    with $m=2$ and $\Psi(x)=(2x+1)/(x+1)$.
    The solid black curve shows the approximation $h(x)\sim x^2/2$.
    The other curves show the endpoint approximations in~\eqref{sub-AC exp}.
    By~\eqref{pr-to-uv}, $r_*=\lim_{n\to\infty}r_n=1/[2(1+v_\infty)]$.
    Thus $v_\infty=-0.01,-0.02,-0.03$ correspond to
    $r_*=100/198,100/196,100/194$, respectively.}
\end{figure}

At criticality, Theorem~\ref{AB} gives the following analogues of the
conjectures of Chen et al.~\cite{CDHLS19} for the two families.
We first consider the geometric-type distribution.

\begin{cor1}\label{cor:critical-geo}
Assume $Z=1$ and that the initial distribution is $G(r_0,p_0)$ with $(u_0,v_0)\in\mathcal{C}$. Then, as $n\to\infty$,
\bitemize
\itm[{\rm(1)}] \label{cor:critical-geo-1} $\mathbb{P}(X_n\neq0)=1-p_n=\frac{2}{(m-1)^2}\cdot\frac1{n^2}
-\frac{8(m+1)}{3(m-1)^3}\cdot\frac{\log n}{n^3}+o\Big(\frac{\log n}{n^3}\Big)$;
\itm[{\rm(2)}] \label{cor:critical-geo-2} $\mathbb{P}(X_n=k\mid X_n\neq0)\longrightarrow\frac{m-1}{m^k}$,\quad $k=1,2,\dots$;
\itm[{\rm(3)}] \label{cor:critical-geo-3} $\mathbb{E}(X_n)=\frac{2m}{(m-1)^3}\cdot\frac1{n^2}
-\frac{8m(m+1)}{3(m-1)^4}\cdot\frac{\log n}{n^3}+o\Big(\frac{\log n}{n^3}\Big)$;
\itm[{\rm(4.1)}] \label{cor:critical-geo-4.1} $\mathbb{E}(s^{X_n})-1=\frac{m(s-1)}{m-s}
\left[\frac{2}{(m-1)^2}\cdot\frac1{n^2}
-\frac{8(m+1)}{3(m-1)^3}\cdot\frac{\log n}{n^3}\right]+o\Big(\frac{\log n}{n^3}\Big)$,\quad $s\in(0,m)$;
\itm[{\rm(4.2)}] \label{cor:critical-geo-4.2} $\mathbb{E}(m^{X_n})-1=\frac{1}{m-1}\cdot\frac1n
-\frac{2(m+1)}{3(m-1)^2}\cdot\frac{\log n}{n^2}+o\Big(\frac{\log n}{n^2}\Big)$.
\eitemize
\end{cor1}

\pagebreak[3]
\begin{cor1}\label{cor:critical-exp}
Assume $Z=1$ and that the initial distribution is $E(\lambda_0,p_0)$ with $(u_0,v_0)\in\mathcal{C}$. Then, as $n\to\infty$,
\bitemize
\itm[{\rm(1)}] \label{cor:critical-exp-1} $\mathbb{P}(X_n\neq0)=1-p_n=\frac{2}{\alpha(e^\alpha-1)}\cdot\frac1{n^2}
-\frac{16}{3\alpha^2(e^\alpha-1)}\cdot\frac{\log n}{n^3}+o\Big(\frac{\log n}{n^3}\Big)$;
\itm[{\rm(2)}] \label{cor:critical-exp-2} $\mathbb{P}(X_n\in\mathrm{d}x\mid X_n\neq0)\longrightarrow\alpha e^{-\alpha x}\,\mathrm{d}x$;
\itm[{\rm(3)}] \label{cor:critical-exp-3} $\mathbb{E}(X_n)=\frac{2}{\alpha^2(e^\alpha-1)}\cdot\frac1{n^2}
-\frac{16}{3\alpha^3(e^\alpha-1)}\cdot\frac{\log n}{n^3}+o\Big(\frac{\log n}{n^3}\Big)$;
\itm[{\rm(4.1)}] \label{cor:critical-exp-4.1} $\mathbb{E}(e^{-\mu X_n})-1=-\frac{2\mu}{\alpha(e^\alpha-1)(\alpha+\mu)}\cdot\frac1{n^2}
+\frac{16\mu}{3\alpha^2(e^\alpha-1)(\alpha+\mu)}\cdot\frac{\log n}{n^3}+o\Big(\frac{\log n}{n^3}\Big)$,\quad $\mu\ge0$;
\itm[{\rm(4.2)}] \label{cor:critical-exp-4.2} $\mathbb{E}(e^{\alpha X_n})-1=\frac{1}{e^\alpha-1}\cdot\frac1n
-\frac{4}{3\alpha(e^\alpha-1)}\cdot\frac{\log n}{n^2}+o\Big(\frac{\log n}{n^2}\Big)$.
\eitemize
\end{cor1}

The corresponding supercritical and subcritical asymptotics follow from
Corollaries~\ref{th-mixgeoasy0} and~\ref{ct-AB} by direct substitution,
with the generating functions and Laplace transforms restricted to their respective domains of convergence.

The remainder of this paper is organized as follows.
Section~2 proves Theorem~\ref{AB} and gives the quantitative relation between $F(\nu_0)$ and $F(u_0,v_0)$.
In Section~3, using Theorem~\ref{AB} and Proposition~\ref{F}, we derive asymptotic expressions for the distribution parameters under both geometric-type and exponential-type initial conditions. 
Corollaries~\ref{cor:critical-geo} and~\ref{cor:critical-exp} then follow from
Corollaries~\ref{th-mixgeoasy0} and~\ref{ct-AB}, respectively.
Section~4 discusses the subcritical invariant curves.
We provide the proof of their existence and uniqueness in Theorem~\ref{sub AC} and of their asymptotic expansions near the endpoints in Theorem~\ref{thm:subcrit-asymptotics}.

\section{Asymptotic behavior of the dynamics}

\setcounter{equation}{0}
In this section we prove Theorem~\ref{AB}, which describes the asymptotic behavior of the
recursion~\eqref{recursion} in the three regimes, and we relate the free energy of the
generalized DR model to the quantity $F(u_0,v_0)$ associated with that recursion.

\medskip\noindent\textit{Proof of Theorem~\ref{AB}-(1).~} 
By~\eqref{PCU} and~\cite[Proposition~1.2]{AHM25+}, under~\eqref{assumption_B} we have
 \[
 u_\infty=v_\infty=\infty,~F(u_0,v_0)=\lim_{n\to\infty}\frac{u_n}{\Psi(\infty)^n}\in(0,\infty).
 \]
As a result, as $n\to\infty$,
 \(
 u_n=F(u_0,v_0)\Psi(\infty)^n+o(\Psi(\infty)^n).
 \)
By the Stolz--Ces\`aro theorem and~\eqref{recursion},
\[
 \lim_{n\to\infty}\frac{v_n}{\Psi(\infty)^n}
 =\lim_{n\to\infty}\frac{u_n}{(\Psi(\infty)-1)\Psi(\infty)^n}
 =\frac{F(u_0,v_0)}{\Psi(\infty)-1}.
\]
This proves both first-order expansions.

For the second-order expansions, assume $\sum_{n\geq0}P_n=\infty$.
Then $P_n>0$ for every $n$, since $P_n=0$ would imply $P_i=0$
for all $i\geq n$. From~\eqref{recursion}, we obtain
 \(
 u_n=u_0\prod_{i=1}^n\Psi(v_i).
 \)
 It follows that
 \[
 F(u_0,v_0)=u_0\prod_{i=1}^{\infty}\frac{\Psi(v_i)}{\Psi(\infty)}\in(0,\infty).
 \]
 This yields
 \[
 \prod_{i=1}^{\infty}\frac{\Psi(\infty)}{\Psi(v_i)}\in(0,\infty) \quad\text{and}\quad \sum_{i=1}^{\infty}\left(\frac{\Psi(\infty)}{\Psi(v_i)}-1\right)<\infty.
 \]
 Consequently, as $n\to\infty$,  
 \beqnn
 u_{n}\ar=\ar F(u_0,v_0)\prod_{i=1}^{\infty}\frac{\Psi(\infty)}{\Psi(v_i)}\prod_{i=1}^{n}\Psi(v_i) \cr
 \ar=\ar
 F(u_0,v_0)\Psi(\infty)^n\exp\left\{\sum_{i=n+1}^{\infty}\log \frac{\Psi(\infty)}{\Psi(v_i)}\right\} \cr
 \ar=\ar
 F(u_0,v_0)\Psi(\infty)^n\exp\left\{-\left[1+o(1)\right]\sum_{i=n+1}^{\infty}\left(1-\frac{\Psi(\infty)}{\Psi(v_i)}\right)\right\} \cr
 \ar=\ar
 F(u_0,v_0)\Psi(\infty)^n\left[1-\sum_{i=n+1}^{\infty}\left(1-\frac{\Psi(\infty)}{\Psi(v_i)}\right)+o\left(\sum_{i=n+1}^{\infty}\left(1-\frac{\Psi(\infty)}{\Psi(v_i)}\right)\right)\right] \cr
 \ar=\ar
 F(u_0,v_0)\Psi(\infty)^n+F(u_0,v_0)P_n+ o\left(P_n\right),
 \eeqnn
 where we set 
 \[
 P_n=\Psi(\infty)^n\sum_{i=n+1}^{\infty}\left(\frac{\Psi(\infty)}{\Psi(v_i)}-1\right).
 \]
 
Letting 
 \(
 \mathcal{F} =F(u_0,v_0),
 \)
 we obtain, as $n\to\infty$,
 \(
 u_n=\mathcal{F}\Psi(\infty)^n+\mathcal{F} P_n+o(P_n).
 \)
 This implies that for every $\varepsilon>0$, there exists $N\in\mathbb{N}$ such that for all $n\geq N$,
 \[
 \mathcal{F}\Psi(\infty)^n+\mathcal{F}P_n-\varepsilon P_n<u_n<\mathcal{F} \Psi(\infty)^n+\mathcal{F}P_n+\varepsilon P_n.
 \]
 For sufficiently large $n$,
 \[
 v_n=v_0+\sum_{i=0}^{N-1}u_i+\sum_{i=N}^{n-1}u_i.
 \]
From this we get
\[
\Bigl|\Bigl(v_n-v_0-\sum_{i=0}^{N-1}u_i+\mathcal{F}\sum_{i=0}^{N-1}P_i
+\frac{\mathcal{F}\Psi(\infty)^{N}}{\Psi(\infty)-1}\Bigr)
-\frac{\mathcal{F}\Psi(\infty)^{n}}{\Psi(\infty)-1}
-\mathcal{F}\sum_{i=0}^{n-1}P_i\Bigr|
<\varepsilon\sum_{i=N}^{n-1}P_i .
\]
That is, with
\[
A_N:=v_0+\sum_{i=0}^{N-1}u_i-\mathcal{F}\sum_{i=0}^{N-1}P_i-\frac{\mathcal{F}\Psi(\infty)^{N}}{\Psi(\infty)-1},
\]
which is a constant once $N$ is fixed,
\[
\left|v_n-A_N-\frac{\mathcal{F}\Psi(\infty)^{n}}{\Psi(\infty)-1}
-\mathcal{F}\sum_{i=0}^{n-1}P_i\right|
<\varepsilon\sum_{i=N}^{n-1}P_i .
\]

Since $\sum_{i=0}^\infty P_i=\infty$ and $N$ is fixed,
we have $|A_N|<\varepsilon\sum_{i=0}^{n-1}P_i$ for all sufficiently large $n$.
The triangle inequality then gives
\[
 \left|v_n-\frac{\mathcal F\Psi(\infty)^n}{\Psi(\infty)-1}
 -\mathcal F\sum_{i=0}^{n-1}P_i\right|
 \leq\varepsilon\sum_{i=N}^{n-1}P_i+|A_N|
 <2\varepsilon\sum_{i=0}^{n-1}P_i.
\]
Since $\varepsilon>0$ is arbitrary, we conclude that, as $n\to\infty$,
 \[
 v_n=\frac{\mathcal{F}\Psi(\infty)^n}{\Psi(\infty)-1}+\mathcal{F}\sum_{i=0}^{n-1}P_i+o\left(\sum_{i=0}^{n-1}P_i\right).
 \]
\qed

\medskip\noindent\textit{Proof of Theorem~\ref{AB}-(2).~}
In the subcritical case, we have
\[
u_{\infty}=0,\quad v_{\infty}<0,\quad F(u_0,v_0)=0.
\]
Since \(v_\infty<0\), assumption~\eqref{assumption_A} and the observation following it imply that
\(
\Psi(v_\infty)<\Psi(0)=1.
\)
Thus,
\(
\sum_{i=1}^{\infty}\bigl(1-\Psi(v_i)\bigr)\;\ge\;\sum_{i=1}^{\infty}\bigl(1-\Psi(v_\infty)\bigr)=+\infty,
\)
and therefore
\(
\prod_{i=1}^{\infty}\Psi(v_i)=0.
\)

From the recursion~\eqref{recursion} we have the exact equality
\(
u_n=u_0\prod_{i=1}^{n}\Psi(v_i),
\)
and therefore
\(
v_{n+1}-v_n=u_n=u_0\prod_{i=1}^{n}\Psi(v_i).
\)
By the Stolz-Cesàro theorem,
\[
\lim_{n\to\infty}\frac{v_n-v_{\infty}}{\prod_{i=1}^{n}\Psi(v_i)}
= \lim_{n\to\infty}\frac{v_{n+1}-v_n}{\prod_{i=1}^{n}\Psi(v_i)(\Psi(v_{n+1})-1)}
= \frac{u_0}{\Psi(v_{\infty})-1}.
\]
This gives, as $n\to\infty$,
\[
v_n=v_{\infty}+\frac{u_0}{\Psi(v_\infty)-1}\prod_{i=1}^n\Psi(v_i)+o\left(\prod_{i=1}^n\Psi(v_i)\right).
\]

As $v_n\le v_\infty$, monotonicity gives $\Psi(v_n)\le\Psi(v_\infty)$, and the identity $u_n=u_0\prod_{k=1}^{n}\Psi(v_k)$ yields
\[
0<u_n\le u_0\,\Psi(v_\infty)^n,\quad n\ge0 .
\]
Since $v_n=v_0+\sum_{j=0}^{n-1}u_j$ and $v_n\uparrow v_\infty$, the series $\sum_{j\ge0}u_j$ converges and
\[
0\le v_\infty-v_n=\sum_{j\ge n}u_j\le u_0\sum_{j\ge n}\Psi(v_\infty)^j=\frac{u_0\,\Psi(v_\infty)^n}{1-\Psi(v_\infty)},\quad n\ge0 .
\]
Let $M=\max_{s\in[v_0,v_\infty]}|\Psi'(s)|$. By the mean value theorem,
\[
0\le 1-\frac{\Psi(v_n)}{\Psi(v_\infty)}
\le\frac{M(v_\infty-v_n)}{\Psi(v_\infty)}
\le\frac{Mu_0}{\Psi(v_\infty)(1-\Psi(v_\infty))}\,\Psi(v_\infty)^n,\quad n\ge0,
\]
whence $\sum_{n\ge1}(1-\Psi(v_n)/\Psi(v_\infty))<\infty$. 
In particular $1-\Psi(v_n)/\Psi(v_\infty)\le\tfrac12$ for $n\ge n_0$.
Using $1-x\ge\mathrm{e}^{-2x}$ for $x\in[0,\tfrac12]$, we obtain, for $m\ge N\ge n_0$,
\[
\prod_{n=N}^{m}\frac{\Psi(v_n)}{\Psi(v_\infty)}\ge\exp\left\{-2\sum_{n=N}^{m}\left(1-\frac{\Psi(v_n)}{\Psi(v_\infty)}\right)\right\}\ge\exp\left\{-2\sum_{n\ge N}\left(1-\frac{\Psi(v_n)}{\Psi(v_\infty)}\right)\right\}>0 .
\]
Hence the partial products $\prod_{n=1}^{m}\Psi(v_n)/\Psi(v_\infty)$ are decreasing in $m$ and are strictly positive, 
so they converge to a limit in $(0,1]$. Consequently
\[
S_{v_\infty}=u_0\prod_{n=1}^{\infty}\frac{\Psi(v_n)}{\Psi(v_\infty)}=\lim_{n\to\infty}\frac{u_n}{\Psi(v_\infty)^n}\in(0,u_0],
\]
and, as $n\to\infty$,
\(
u_n=S_{v_\infty}\Psi(v_\infty)^n+o(\Psi(v_\infty)^n).
\)

As in the supercritical case, we obtain, as $n\to\infty$,
\[
 u_n=S_{v_\infty}\Psi(v_\infty)^n+S_{v_\infty}Q_n+o(Q_n),
\]
where
\[
 Q_n=\Psi(v_\infty)^n\sum_{i=n+1}^{\infty}
 \left(\frac{\Psi(v_\infty)}{\Psi(v_i)}-1\right).
\]
If $Q_n=0$, then $\Psi(v_i)=\Psi(v_\infty)$ for all $i>n$.
The recursion then gives $u_{i+1}=u_i\Psi(v_\infty)$ for all $i\geq n$,
so $u_i/\Psi(v_\infty)^i$ is constant for $i\geq n$ and equals its limit $S_{v_\infty}$.
Hence, for every $i\geq n$,
\[
 u_i=S_{v_\infty}\Psi(v_\infty)^i,\quad
 v_\infty-v_i=\sum_{j=i}^{\infty}u_j
 =\frac{S_{v_\infty}\Psi(v_\infty)^i}{1-\Psi(v_\infty)}.
\]
Since $\Psi(v_i)\geq\Psi(v_0)>0$, the mean value estimate above gives
\[
 0\leq Q_n
 \leq C\Psi(v_\infty)^n
 \sum_{i=n+1}^{\infty}\Psi(v_\infty)^i
 =O\bigl(\Psi(v_\infty)^{2n}\bigr).
\]
Since $Q_i\geq0$, summing the remainders gives
$\sum_{i=n}^{\infty}o(Q_i)=o(\sum_{i=n}^{\infty}Q_i)$.
Thus $v_n=v_\infty-\sum_{i=n}^{\infty}u_i$ yields
\[
v_n=v_{\infty}-\frac{S_{v_\infty}}{1-\Psi(v_\infty)}\Psi(v_\infty)^n-S_{v_\infty}\sum_{i=n}^{\infty}Q_i+o\left(\sum_{i=n}^{\infty}Q_i\right),\quad n\to\infty.
\]
\qed

\medskip\noindent\textit{Proof of Theorem~\ref{AB}-(3).~} 
In the critical case, we have
\[
u_{\infty}=v_\infty=0,~ F(u_0,v_0)=0.
\]
Define the difference operator $\Delta$ by $\Delta a_n=a_{n+1}-a_n$ for any sequence $\{a_n\}$, and let
\[
\Delta^2a_n=\Delta(\Delta a_n)=a_{n+2}-2a_{n+1}+a_n.
\]
By direct calculation,
\[ 
\Delta^2v_n=v_{n+2}-2v_{n+1}+v_n=u_{n+1}-\Delta v_n=u_n\Psi(v_{n+1})-\Delta v_n=(\Psi(v_{n+1})-1)\Delta v_n.
\]

Applying the Stolz-Ces\`aro theorem gives
\beqnn
\lim_{n\to\infty}\frac{v_n v_{n+1}}{v_{n+1}-v_n}\ar=\ar\lim_{n\to\infty}\frac{(v_{n+2}-v_n)v_{n+1}}{\Delta^2v_n} \cr
\ar=\ar 
\lim_{n\to\infty}\frac{(\Delta v_n+\Delta v_{n+1})v_{n+1}}{\Delta v_n(\Psi(v_{n+1})-1)}\cr
\ar=\ar
\lim_{n\to\infty}\left(1+\frac{\Delta v_{n+1}}{\Delta v_n}\right)\frac{1}{\Psi'(0)} \cr
\ar=\ar1+\lim_{n\to\infty}\frac{u_{n+1}}{u_n}=1+\lim_{n\to\infty}\Psi(v_{n+1})=2.
\eeqnn
It follows that
\[
\lim_{n\to\infty}nv_n=\lim_{n\to\infty}\frac{1}{\frac{1}{v_{n+1}}-\frac{1}{v_n}}=\lim_{n\to\infty}\frac{v_nv_{n+1}}{v_n-v_{n+1}}=-2,
\]
and as $n\to\infty$, 
\(
u_n=v_{n+1}-v_n\sim\frac{v_nv_{n+1}}{2}\sim\frac{2}{n^2}.
\)
That is, 
\[
v_n\sim-\frac{2}{n},\quad u_n\sim\frac{2}{n^2},\quad n\to\infty.
\]

Proceeding further,
\beqnn
    \Delta\left(\Delta v_n-\frac{v_nv_{n+1}}{2}\right)\ar=\ar\Delta ^2 v_n-\frac{1}{2}(v_{n+2}v_{n+1}-v_{n+1}v_n) \cr
    \ar=\ar
    \Delta ^2 v_n-\frac{1}{2}v_{n+1}\Delta v_{n+1}-\frac{1}{2}v_{n+1}\Delta v_n \cr
    \ar=\ar
    \Delta ^2 v_n-\frac{1}{2}v_{n+1}\Delta v_{n+1}+\frac{1}{2}v_{n+1}\Delta v_n-v_{n+1}\Delta v_n \cr
    \ar=\ar
    \Delta ^2 v_n-\frac{1}{2}v_{n+1}\Delta ^2 v_n-v_{n+1}\Delta v_n \cr
    \ar=\ar
    \left[\left(1-\frac{v_{n+1}}{2}\right)(\Psi(v_{n+1})-1)-v_{n+1}\right]\Delta v_n.
\eeqnn
Using the Taylor expansion of $\Psi(x)$ at $x=0$, namely $\Psi(x)=1+x+\frac{\Psi''(0)}{2}x^2+o(x^2)$, together with the asymptotic behaviors $v_n\sim-\frac{2}{n}$ and $\Delta v_n\sim\frac{2}{n^2}$ as $n\to\infty$, substitution yields
\beqnn
\Delta\left(\Delta v_n-\frac{v_nv_{n+1}}{2}\right)\ar=\ar\left[\left(1-\frac{v_{n+1}}{2}\right)\left(v_{n+1}+\frac{\Psi''(0)}{2}v_{n+1}^2+o(v_{n+1}^2)\right)-v_{n+1}\right]\Delta v_n \cr
\ar=\ar
\left(\frac{\Psi''(0)-1}{2}v_{n+1}^2+o(v_{n+1}^2)\right)\Delta v_n \cr
\ar=\ar
\frac{4(\Psi''(0)-1)}{n^4}+o\left(\frac{1}{n^4}\right),\quad n\to\infty.
\eeqnn
Since
\[
 n^4\bigl((n+1)^{-3}-n^{-3}\bigr)
 =-\frac{n(3n^2+3n+1)}{(n+1)^3}\longrightarrow-3,
\]
another application of the Stolz-Ces\`aro theorem gives
\[
\begin{aligned}
 \lim_{n\to\infty}n^3\left(\Delta v_n-\frac{v_nv_{n+1}}{2}\right)
 &=\lim_{n\to\infty}
 \frac{n^4\Delta\left(\Delta v_n-\frac{v_nv_{n+1}}{2}\right)}
 {n^4\bigl((n+1)^{-3}-n^{-3}\bigr)}\\
 &=-\frac{4}{3}\bigl(\Psi''(0)-1\bigr).
\end{aligned}
\]

Moreover,
\beqnn
    \lim_{n\to\infty}\frac{(\frac{1}{v_n}-\frac{1}{v_0})+\frac{n}{2}}{\log n}\ar=\ar\lim_{n\to\infty}\frac{(\frac{1}{v_{n+1}}-\frac{1}{v_n})+\frac{1}{2}}{\log(1+\frac{1}{n})} \cr
    \ar=\ar
    \lim_{n\to\infty}\frac{(\frac{1}{v_{n+1}}-\frac{1}{v_n})+\frac{1}{2}}{\frac{1}{n}} \cr
    \ar=\ar
    \lim_{n\to\infty}-\frac{n\left[\Delta v_n -\frac{v_nv_{n+1}}{2}\right]}{v_nv_{n+1}}=\frac{\Psi''(0)-1}{3}.
\eeqnn
That is, 
\[
\frac{1}{v_n}=-\frac{n}{2}+\frac{\Psi''(0)-1}{3}\log n+o(\log n),\quad n\to \infty.
\]
Using the Taylor expansion of $\frac{1}{1-x}$, we obtain
\beqnn
    v_n\ar=\ar\left[-\frac{n}{2}+\frac{\Psi''(0)-1}{3}\log n+o(\log n)\right]^{-1} \cr
       \ar=\ar
       -\frac{2}{n}\cdot\left[1-\frac{2(\Psi''(0)-1)}{3}\frac{\log n}{n}+o\left(\frac{\log n}{n}\right)\right]^{-1} \cr
       \ar=\ar
       -\frac{2}{n}\cdot\left[1+\frac{2(\Psi''(0)-1)}{3}\frac{\log n}{n}+o\left(\frac{\log n}{n}\right)\right] \cr
       \ar=\ar
       -\frac{2}{n}-\frac{4(\Psi''(0)-1)}{3}\frac{\log n}{n^2}+o\left(\frac{\log n}{n^2}\right),\quad n\to\infty.
\eeqnn

Finally, we deduce the expansion of $u_n$. Since $u_n=u_{n-1}\Psi(v_n)$ and
$\Psi(0)=\Psi'(0)=1$, Taylor's formula gives $\log\Psi(v)=v+O(v^2)$ as $v\to0$,
so that
\[
\log u_n=\log u_0+\sum_{k=1}^{n}\log\Psi(v_k)
=\log u_0+\sum_{k=1}^{n}v_k+S+O(1/n),\quad n\to\infty,
\]
where $S:=\sum_{k\ge1}\bigl(\log\Psi(v_k)-v_k\bigr)$ is a convergent series with tail $O(1/n)$.
The expansion of \(v_k\) implies that for every \(\varepsilon>0\) and all sufficiently large \(k\),
\[
\left|
v_k+\frac2k+
\frac{4(\Psi''(0)-1)}3\frac{\log k}{k^2}
\right|
\le \varepsilon\frac{\log k}{k^2}.
\]
Summing the preceding inequality over \(k>n\), we obtain, for every \(\varepsilon>0\) and all sufficiently large \(n\),
\[
\begin{aligned}
&\left|
\sum_{k>n}\left(v_k+\frac2k\right)
+\frac{4(\Psi''(0)-1)}3
\sum_{k>n}\frac{\log k}{k^2}
\right|\\
&\quad\le
\sum_{k>n}\left|
v_k+\frac2k+
\frac{4(\Psi''(0)-1)}3\frac{\log k}{k^2}
\right|
\le\varepsilon\sum_{k>n}\frac{\log k}{k^2}.
\end{aligned}
\]
Using
\(
\sum_{k>n}\frac{\log k}{k^2}
=\frac{\log n+1}{n}
+o \left(\frac{\log n}{n}\right),
\)
we deduce
\[
\limsup_{n\to\infty}\frac{n}{\log n}
\left|
\sum_{k>n}\left(v_k+\frac2k\right)
+\frac{4(\Psi''(0)-1)}3
\sum_{k>n}\frac{\log k}{k^2}
\right|
\le\varepsilon.
\]
Since \(\varepsilon>0\) is arbitrary, it follows that
\[
\begin{aligned}
\sum_{k>n}\left(v_k+\frac2k\right)
&=-\frac{4(\Psi''(0)-1)}3
\sum_{k>n}\frac{\log k}{k^2}
+o\!\left(\frac{\log n}{n}\right)\\
&=-\frac{4(\Psi''(0)-1)}3
\left[
\frac{\log n+1}{n}
+o\left(\frac{\log n}{n}\right)
\right]
+o\left(\frac{\log n}{n}\right)\\
&=-\frac{4(\Psi''(0)-1)}3\frac{\log n}{n}
+o\left(\frac{\log n}{n}\right).
\end{aligned}
\]
Together with \(\sum_{k=1}^{n}k^{-1}=\log n+\gamma+O(n^{-1})\), this yields
\[
\begin{aligned}
\sum_{k=1}^{n}v_k
&=-2\sum_{k=1}^{n}\frac1k
+\sum_{k\ge1}\left(v_k+\frac2k\right)
-\sum_{k>n}\left(v_k+\frac2k\right)\\
&=-2\log n+C_1
+\frac{4(\Psi''(0)-1)}3\frac{\log n}{n}
+o\left(\frac{\log n}{n}\right),
\end{aligned}
\]
where
\[
C_1:=\sum_{k\ge1}\left(v_k+\frac2k\right)-2\gamma.
\]
Since $O(1/n)=o(\log n/n)$, we obtain
\[
\log u_n
=-2\log n+C
+\frac{4(\Psi''(0)-1)}3\frac{\log n}{n}
+o\left(\frac{\log n}{n}\right),
\quad C:=\log u_0+S+C_1.
\]
Exponentiating both sides and using \(e^t=1+t+O(t^2)\),
we obtain
\[
u_n=\frac{e^C}{n^2}
\left[
1+\frac{4(\Psi''(0)-1)}3\frac{\log n}{n}
+o\left(\frac{\log n}{n}\right)
\right].
\]
Since \(n^2u_n\to2\), we have \(e^C=2\). Therefore,
\[
u_n=\frac2{n^2}
+\frac{8(\Psi''(0)-1)}3\frac{\log n}{n^3}
+o\left(\frac{\log n}{n^3}\right),
\quad n\to\infty.
\]
\qed

The proof of Theorem~\ref{AB} is complete.
Both types of initial distribution are conveniently parametrized as follows.
A \emph{linear fractional distribution} $LF(\alpha,\beta)$, $\alpha,\beta>0$ with $\alpha+\beta\ge1$, 
is defined by its Laplace transform
\[
\mathbb E(e^{-\mu X})=1-\frac{1-e^{-\mu}}{\alpha+\beta(1-e^{-\mu})},\quad \mu\ge0,
\]
and a \emph{continuous linear fractional distribution} $CLF(\lambda,p)$, 
$\lambda>0$ and $p\in[0,1]$, by
\[
\mathbb E(e^{-\mu X})=p+\frac{(1-p)\lambda}{\lambda+\mu},\quad \mu>-\lambda .
\]
Under~\eqref{CZ}, the recursion~\eqref{DRG} preserves the continuous linear
fractional family. If $Z$ is also integer-valued, it preserves the discrete
linear fractional family as well~\cite{AHM25+}.
The means of $LF(\alpha,\beta)$ and $CLF(\lambda,p)$ are $1/\alpha$
and $(1-p)/\lambda$, respectively.

We close this section by comparing the two free energies introduced in Section~1, 
namely $F(\nu_0)$ defined in \eqref{FREEENERGY} and $F(u_0,v_0)$ defined in \eqref{F-E}.
The two limits differ exactly by the factor $\mathbb E(X_n)/u_n$, 
and the proposition below shows that this factor is independent of $n$.

\begin{pro1}\label{F}
Assume~\eqref{CZ}. Let $\nu_0=LF(\alpha_0,\beta_0)$ or
$\nu_0=CLF(\lambda_0,p_0)$ with $p_0<1$ in the latter case.
In the discrete case, assume in addition that $Z$ is integer-valued.
Let $(u_n,v_n)_{n\ge0}$ be the associated solution of~\eqref{recursion} given by the
reparametrization of~\cite{AHM25+}. Then
\[
\mathbb E(X_n)=C\,u_n,\quad n\ge0,
\]
and consequently
\[
F(\nu_0)=C\cdot F(u_0,v_0),\quad C:=\frac{\mathbb E(X_0)}{u_0}.
\]
For each fixed family, $C$ depends only on $\theta$ and the law of $Z$.
In particular, it is independent of $n$ and the initial parameters.
\end{pro1}

\bproof
By Alsmeyer et al.~\cite[Propositions~2.5 and~2.11]{AHM25+}, the
reparametrization in each family gives
\[
 u_n=c_{\mathrm{LF}}\frac{1}{\alpha_n}
 \quad\text{or}\quad
 u_n=c_{\mathrm{CLF}}\frac{1-p_n}{\lambda_n},
\]
respectively, where both positive factors depend only on $\theta$
and the law of $Z$. Comparing with the means above gives
$\mathbb E(X_n)=C u_n$, with $C=1/c_{\mathrm{LF}}$ in the discrete
case and $C=1/c_{\mathrm{CLF}}$ in the continuous case.
Since $\mathbb E\eta=1/\theta$,
\[
F(\nu_0)=\lim_{n\to\infty}(\mathbb E\eta)^{-n}\mathbb E(X_n)
=C\lim_{n\to\infty}\theta^{\,n}u_n .
\]
On the other hand $\Psi(\infty)=1/\theta=\mathbb E\eta$ and, by~\eqref{F-E},
\[
F(u_0,v_0)=\lim_{n\to\infty}\frac{u_n}{\Psi(\infty)^n}
=\lim_{n\to\infty}\theta^{n}u_n .
\]
Comparing the two expressions yields $F(\nu_0)=C\cdot F(u_0,v_0)$.
\eproof

\section[Applications to Geometric-Type and Exponential-Type Distributions]{Applications to Geometric-Type and \\ Exponential-Type Distributions}
\setcounter{equation}{0}

Throughout this section we specialize to the case $Z=1$.
We first relate the limiting parameters
in Examples~\ref{ex:geo} and~\ref{ex:exp} to the three regimes of~\eqref{recursion}.

\subsection{Parameter recursions and their limits}
For the geometric-type family, Li and Zhang~\cite[Theorem~1.1]{LZAB} obtained
\beqlb\label{rp-recursion}
r_{n+1}=\frac{r_n}{m-(m-1)p_n},\quad p_{n+1}=1-(1-r_{n+1})\left(1-\frac{r_{n+1}p_n}{r_n}\right).
\eeqlb
Here $G(r_n,p_n)=LF(\alpha_n,\beta_n)$ with
$\alpha_n=r_n/(1-p_n)$ and $\beta_n=(1-r_n)/(1-p_n)$.
Substituting~\eqref{pr-to-uv} into~\eqref{rp-recursion} gives~\eqref{recursion}
with the function $\Psi$ in Example~\ref{ex:geo}.

The convergence of the sequence \((r_n, p_n)\) was established~\cite[Theorem 1.2]{LZAB}.
From their results, we know that the limits \(r_*:=\lim_{n\to\infty}r_n\) and
\(p_* := \lim_{n\to\infty} p_n\) exist, and the three regimes are characterized by
\beqlb \label{r_*,p_*}
\begin{array}{l}
\text{(1)}\quad \text{the system is supercritical} \Longleftrightarrow r_* = 0,\ p_* = 0,\\[4pt]
\text{(2)}\quad \text{the system is critical} \Longleftrightarrow r_* = 1 - m^{-1},\ p_* = 1,\\[4pt]
\text{(3)}\quad \text{the system is subcritical} \Longleftrightarrow 1 - m^{-1} < r_* < 1,\ p_* = 1.
\end{array}
\eeqlb
In this case, the free energy is given by
\beqlb\label{DEF-FE-INFTY}
F(\nu_0)=\lim_{n\to\infty}m^{-n}\mathbb{E}(X_n)\in [0,\infty).
\eeqlb

For the exponential-type family, $E(\lambda_n,p_n)=CLF(\lambda_n,p_n)$.
Li and Zhang~\cite[Theorem~1.1]{LiZhexp} obtained
\beqlb\label{lp-recursion}
\lambda_{n+1}=\frac{\lambda_n}{1+(e^{\alpha}-1)(1-p_n)},\quad
1-p_{n+1}=e^\alpha(1-p_n)e^{-\lambda_{n+1}}\frac{\lambda_{n+1}}{\lambda_n}.
\eeqlb
Using~\eqref{lr-uv}, we obtain~\eqref{recursion} with the function $\Psi$
in Example~\ref{ex:exp}.

The convergence of the sequence $(\lambda_n, p_n)$ was established~\cite[Theorem 1.2]{LiZhexp}.
From their results, we know that the limits $\lambda_*:=\lim_{n\to\infty} \lambda_n$ and
$p_*:=\lim_{n\to\infty} p_n$ exist, and the three regimes are characterized by
\beqlb \label{l_*,r_*}
\begin{array}{l}
\text{(1)}\quad \text{the system is supercritical} \Longleftrightarrow \lambda_* = 0,\ p_* = 0,\\[4pt]
\text{(2)}\quad \text{the system is critical} \Longleftrightarrow \lambda_* = \alpha,\ p_* = 1,\\[4pt]
\text{(3)}\quad \text{the system is subcritical} \Longleftrightarrow \lambda_* > \alpha,\ p_* = 1.
\end{array}
\eeqlb
In this case, the free energy is given by
\beqlb\label{DEF-E-FE-INFTY}
   F(\nu_0) = \lim_{n\to\infty} e^{-\alpha n} \mathbb{E}(X_n) \in [0,\infty).
\eeqlb

\medskip\noindent\textit{Proof of~\eqref{r_*,p_*} and~\eqref{l_*,r_*}.~}
The inverse of~\eqref{pr-to-uv} is
\beqlb\label{uv-to-pr}
r_n=\frac{(m-1)^2}{m(v_n+m-1)},\quad p_n=1-\frac{u_n}{(m-1)(v_n+m-1)}.
\eeqlb

Similarly, the inverse of~\eqref{lr-uv} is
\beqlb\label{uv-lr}
\lambda_n=\frac{\alpha^2}{v_n+\alpha}, \quad p_n=1-\frac{u_n}{(e^{\alpha}-1)(v_n+\alpha)}.
\eeqlb

In the supercritical case, 
Theorem~\ref{AB}-(1) gives \(u_n/v_n\to\Psi(\infty)-1\), 
so the first inverse formula yields \(r_n\to0\) and \(\lambda_n\to0\), 
while the second yields \(1-p_n\to1\). 

In the critical case \(v_n\to0\), 
so the first inverse formula yields \(r_n\to1-1/m\) and \(\lambda_n\to\alpha\), 
while the second yields \(1-p_n\to0\). 

In the subcritical case \(v_n\to v_\infty<0\), the first formula yields
\[
r_n\to\frac{(m-1)^2}{m(v_\infty+m-1)}>1-\frac1m,
\quad
\lambda_n\to\frac{\alpha^2}{v_\infty+\alpha}>\alpha,
\]
and the second again yields \(1-p_n\to0\). This proves \eqref{r_*,p_*} and \eqref{l_*,r_*}.
\qed

\subsection{Geometric-type parameter asymptotics}
Applying Theorem~\ref{AB} to Example~\ref{ex:geo}, we recover
the parameter expansions of Li and Zhang~\cite{LZAB} for the geometric-type family.

\begin{cor1}\label{th-mixgeoasy0}
    Assume $Z=1$ and $\nu_0=G(r_0,p_0)$ as in Example~\ref{ex:geo}. The following results hold:
\bitemize

\itm[{\rm(1)}] {\rm(Supercritical case)} When $r_*=0$ and $p_*=0$, we have
 \beqlb\label{F_infty}
F(\nu_0) = \frac{1}{r_0}\prod_{i=0}^\infty \Big[1-\frac{(m-1)p_i}{m}\Big]
 =
\frac{1-p_0}{r_0}\prod_{i=1}^{\infty} (1-r_i)\in (0,\infty)
 \eeqlb
and, as $n\to \infty$,
 \beqnn
\left\{\begin{aligned}
r_n&= \frac{1}{F(\nu_0) m^n} - \frac{n}{F(\nu_0)^2m^{ 2n}} + o\Big(\frac{n}{m^{2n}}\Big), \cr
p_n&= \frac{n}{F(\nu_0) m^{ n}} + \Big(\frac{p_0}{r_0} -  Q\Big)\frac{1}{F(\nu_0) m^n} - \frac{n^2}{F(\nu_0)^2m^{ 2n}} + o\Big(\frac{n^2}{m^{2n}}\Big),
\end{aligned}\right.
 \eeqnn
where $ Q:= \sum_{i=0}^\infty \frac{p_i}{m-(m-1)p_i}< \infty$.

\itm[{\rm(2)}] {\rm(Subcritical case)} When $1-m^{-1}< r_*< 1$ and $p_*=1$, we have $F(\nu_0)= 0$ and, as $n\to \infty$,
 \beqnn
\left\{\begin{aligned}
r_n&=  r_* + \frac{Kr_*^2\gamma_*^n}{1-\gamma_*} + \Big(1+\frac{mr_*}{1-\gamma_*^2}\Big) \frac{ K^2r_*^3\gamma_*^{2n}}{(1-\gamma_*)^2} + o(\gamma_*^{2n}), \cr
p_n&= 1 - \frac{Kr_*\gamma_*^n}{m-1} - \Big(1 +\frac{mr_*} {1-\gamma_*}\Big) \frac{K^2r_*^2\gamma_*^{2n}}{(m-1)(1-\gamma_*)} + o(\gamma_*^{2n}),
\end{aligned}\right.
 \eeqnn
where $\gamma_*= m(1-r_*)$ and
 \beqnn
K= \frac{r_0-r_1}{r_0r_1}\prod_{i=1}^\infty \frac{1-r_i}{1-r_*}\in (0,\infty).
 \eeqnn

\itm[{\rm(3)}] {\rm(Critical case)} When $r_*= 1-m^{-1}$ and $p_*=1$, we have $F(\nu_0)=0$ and, as $n\to \infty$,
 \beqnn
\left\{\begin{aligned}
r_n&= 1-\frac{1}{m} + \frac{2}{mn} - \frac{4(m+1)\log n}{3m(m-1)n^2} + o\Big(\frac{\log n}{n^2}\Big), \\
p_n&= 1 - \frac{2}{(m-1)^2n^2}  + \frac{8(m+1)\log n}{3(m-1)^3 n^3} + o\Big(\frac{\log n}{n^3}\Big).
\end{aligned}\right.
 \eeqnn

 \eitemize
\end{cor1}

\medskip\noindent\textit{Proof of Corollary~\ref{th-mixgeoasy0}-(1).~}
By~\eqref{recursion} and Example~\ref{ex:geo},
\(
u_{n+1}/u_n=m(1-r_{n+1}),
\)
hence
\[
u_n=u_0m^n\prod_{i=1}^{n}(1-r_i),
\quad
F(u_0,v_0)=u_0\prod_{i=1}^{\infty}(1-r_i).
\]
Since $\mathbb E(X_n)=\frac{m}{(m-1)^3}u_n$, Proposition~\ref{F} gives
\[
F(\nu_0)=\frac{m}{(m-1)^3}F(u_0,v_0)
=\frac{1-p_0}{r_0}\prod_{i=1}^{\infty}(1-r_i).
\]

In the supercritical case, \(u_nr_n\to(m-1)^3/m\) and \(u_n\sim F(u_0,v_0)m^n\), so
\(
r_n\sim[F(\nu_0)m^n]^{-1}.
\)
Since
\(
m/\Psi(v_i)-1=r_i/(1-r_i)\sim r_i,
\)
we obtain
\[
P_n=m^n(1+o(1))\sum_{i=n+1}^{\infty}r_i
=\frac{1}{F(\nu_0)(m-1)}+o(1).
\]
Since \(P_n\) has a positive limit, \(\sum_{n\ge0}P_n=\infty\), and Theorem~\ref{AB}-(1) gives
\[
u_n=F(u_0,v_0)m^n+\frac{(m-1)^2}{m}+o(1),
\quad
v_n=\frac{F(u_0,v_0)m^n}{m-1}+\frac{(m-1)^2}{m}n+o(n).
\]
Consequently, as $n\to\infty$,
\beqnn
      r_n \ar=\ar \frac{(m-1)^2}{m}\cdot \frac{1}{v_n+m-1} =
      \frac{(m-1)^3}{F(u_0,v_0)m^{n+1}}\cdot\left[1+\frac{(m-1)^3n+o(n)}{F(u_0,v_0)m^{n+1}}\right]^{-1} \cr
      \ar=\ar
      \frac{1}{F(\nu_0) m^n}\cdot\left[1-\frac{n}{F(\nu_0) m^{n}}+o\left(\frac{n}{m^n}\right)\right] =
      \frac{1}{F(\nu_0) m^n}-\frac{n}{F(\nu_0)^2 m^{2n}}+o\left(\frac{n}{m^{2n}}\right).
\eeqnn

As shown by Li and Zhang~\cite[Proof of Theorem 1.3-(1)]{LZAB}, the second-order asymptotic expression for $p_n$ follows directly from the expression for $r_n$.
\qed

\medskip\noindent\textit{Proof of Corollary~\ref{th-mixgeoasy0}-(2).~}
 In the subcritical case we have \(v_\infty=\frac{(m-1)^2}{mr_*}-m+1\) and \(\Psi(v_\infty)=m(1-r_*)=\gamma_*\). Li and Zhang~\cite[Proof of Theorem 1.3-(2)]{LZAB} have shown that $\prod_{i=1}^{\infty}\frac{1-r_i}{1-r_*}\in(0,\infty)$. 
Hence,
\[
S_{v_\infty}=u_0\prod_{i=1}^{\infty}\frac{\Psi(v_i)}{\Psi(v_\infty)}=u_0\prod_{i=1}^{\infty}\frac{1-r_i}{1-r_*}=\frac{(m-1)^2}{m}K\in(0,\infty).
\]

By Theorem~\ref{AB}-(2),
\[
v_n=v_\infty-\frac{S_{v_\infty}}{1-\gamma_*}\gamma_*^n+o(\gamma_*^n).
\]
Since \(v_\infty+m-1=\frac{(m-1)^2}{mr_*}\), the inverse transformation gives
\[
r_n=\frac{(m-1)^2}{m(v_n+m-1)}
=r_*+\frac{Kr_*^2}{1-\gamma_*}\gamma_*^n+o(\gamma_*^n).
\]

Hence
\[
Q_n=\gamma_*^n\sum_{i=n+1}^{\infty}\frac{r_i-r_*}{1-r_i}
=\frac{J\gamma_*}{1-\gamma_*}\gamma_*^{2n}+o(\gamma_*^{2n}),
\quad
J=\frac{Kr_*^2}{(1-\gamma_*)(1-r_*)}.
\]
Theorem~\ref{AB}-(2) then yields
\[
u_n=S_{v_\infty}\gamma_*^n+S_{v_\infty}\frac{J\gamma_*}{1-\gamma_*}\gamma_*^{2n}+o(\gamma_*^{2n}),
\]
\[
v_n=v_\infty-\frac{S_{v_\infty}}{1-\gamma_*}\gamma_*^n
-\frac{S_{v_\infty}J\gamma_*}{(1-\gamma_*)(1-\gamma_*^2)}\gamma_*^{2n}+o(\gamma_*^{2n}).
\]

From this we obtain the second-order estimate for \(r_n\):
\beqnn
r_n\ar=\ar
r_*\left[1-\frac{Kr_*}{1-\gamma_*}\gamma_*^n
-\frac{KJ\gamma_*r_*}{(1-\gamma_*)(1-\gamma_*^2)}\gamma_*^{2n}+o(\gamma_*^{2n})\right]^{-1} \cr
\ar=\ar
r_*+\frac{Kr_*^2}{1-\gamma_*}\gamma_*^n
+\left[\frac{K^2r_*^3}{(1-\gamma_*)^2}
+\frac{KJ\gamma_*r_*^2}{(1-\gamma_*)(1-\gamma_*^2)}\right]\gamma_*^{2n}+o(\gamma_*^{2n}) \cr
\ar=\ar
r_*+\frac{Kr_*^2}{1-\gamma_*}\gamma_*^n
+\left(1+\frac{mr_*}{1-\gamma_*^2}\right)
\frac{K^2r_*^3}{(1-\gamma_*)^2}\gamma_*^{2n}+o(\gamma_*^{2n}), \quad n\to\infty.
\eeqnn

As shown by Li and Zhang~\cite[Proof of Theorem 1.3-(2)]{LZAB}, the second-order asymptotic expression for \(p_n\) follows directly from the expression for \(r_n\).
\qed

\medskip\noindent\textit{Proof of Corollary~\ref{th-mixgeoasy0}-(3).~}
We have \(\Psi''(0)=\frac{2}{1-m}\) and, by Theorem~\ref{AB}-(3),
\beqnn
u_n\ar=\ar \frac{2}{n^2}-\frac{8(m+1)}{3(m-1)}\frac{\log n}{n^3}+o\left(\frac{\log n}{n^3}\right),\quad n\to\infty, \cr
v_n\ar=\ar -\frac{2}{n}+\frac{4(m+1)}{3(m-1)}\frac{\log n}{n^2}+o\left(\frac{\log n}{n^2}\right),\quad n\to\infty.
\eeqnn
Direct computation yields
\beqnn
r_n \ar=\ar \frac{(m-1)^2}{m(v_n+m-1)} \cr
\ar=\ar \frac{m-1}{m}\cdot\left[1-\frac{2}{(m-1)n}+\frac{4(m+1)}{3(m-1)^2}\frac{\log n}{n^2}+o\left(\frac{\log n}{n^2}\right)\right]^{-1} \cr
\ar=\ar \frac{m-1}{m}\cdot\left[1+\frac{2}{(m-1)n}-\frac{4(m+1)}{3(m-1)^2}\frac{\log n}{n^2}+o\left(\frac{\log n}{n^2}\right)\right] \cr
\ar=\ar 1-\frac{1}{m}+\frac{2}{mn}-\frac{4(m+1)}{3m(m-1)}\frac{\log n}{n^2}+o\left(\frac{\log n}{n^2}\right),\quad n\to\infty.
\eeqnn
Similarly,
\beqnn
1-p_n \ar=\ar \frac{u_n}{(m-1)(v_n+m-1)} \cr
\ar=\ar \frac{1}{(m-1)^2}\cdot \left[1+\frac{2}{(m-1)n}+o\left(\frac{1}{n}\right)\right] \cdot \left[\frac{2}{n^2}-\frac{8(m+1)}{3(m-1)}\frac{\log n}{n^3}+o\left(\frac{\log n}{n^3}\right)\right]\cr
\ar=\ar \frac{2}{(m-1)^2n^2}-\frac{8(m+1)}{3(m-1)^3}\frac{\log n}{n^3}+o\left(\frac{\log n}{n^3}\right).
\eeqnn
Therefore,
\[
p_n= 1 - \frac{2}{(m-1)^2n^2}  + \frac{8(m+1)\log n}{3(m-1)^3 n^3} + o\left(\frac{\log n}{n^3}\right),\quad n\to\infty.
\]
\qed

\subsection{Exponential-type parameter asymptotics}
For the exponential-type family in Example~\ref{ex:exp}, Li and Zhang~\cite{LiZhexp}
obtained the leading-order asymptotics of $(\lambda_n,p_n)$ in the supercritical
and subcritical regimes. The following corollary gives the second-order terms
in both regimes.
\begin{cor1}\label{ct-AB}
    Assume $Z=1$ and $\nu_0=E(\lambda_0,p_0)$ as in Example~\ref{ex:exp}. The following results hold:
    \bitemize

    \itm[{\rm(1)}] {\rm(Supercritical case)} When $\lambda_*=0$ and $p_*=0$, we have
    \beqlb\label{e-t F_infty}
    F(\nu_0)=\frac{1-p_0}{\lambda_0}\prod_{i=1}^{\infty} e^{-\lambda_i}\in (0,\infty)
    \eeqlb
    and, as $n\to \infty$,
    \beqnn
    \left\{\begin{aligned}
    \lambda_n&= \frac{1}{F(\nu_0)}\cdot e^{-\alpha n}-\frac{1}{ F(\nu_0)^2 }\cdot ne^{-2\alpha n}+o(ne^{-2\alpha n}), \cr
    p_n&=\frac{n+C_E}{F(\nu_0)}e^{-\alpha n}+o(e^{-\alpha n}),
    \end{aligned}\right.
    \eeqnn
    where the constant $C_E$ depends on the initial parameters and is given by
    \[
    C_E:=\frac{p_0}{\lambda_0}+\sum_{i=1}^{\infty}
    \left[(1-p_i)\frac{e^{\lambda_i}-1}{\lambda_i}-1\right].
    \]

    \itm[{\rm(2)}] {\rm(Subcritical case)} When $ \lambda_*>\alpha $ and $p_*=1$, we have $F(\nu_0)= 0$, 
    \beqnn
    S_{v_\infty}=\alpha^2(e^\alpha-1)\frac{1-p_0}{\lambda_0}\prod_{i=1}^\infty e^{\lambda_*-\lambda_i}\in (0,\infty)
    \eeqnn
    and, as $n\to \infty$,
    \beqnn
    \left\{\begin{aligned}
    \lambda_n&= \lambda_*+\frac{S_{v_\infty}\lambda_*^2}{\alpha^2(1-\tau_*)}\tau_*^n +\frac{S_{v_\infty}^2\lambda_*^3(1-\tau_*^2+\lambda_*\tau_*)}{\alpha^4(1-\tau_*)^2(1-\tau_*^2)}\tau_*^{2n}+o(\tau_*^{2n}), \cr
    p_n&=1-\frac{S_{v_\infty}\lambda_*}{\alpha^2(e^{\alpha}-1)}\tau_*^n-\frac{S_{v_\infty}^2\lambda_*^2(1-\tau_*+\lambda_*\tau_*)}{\alpha^4(e^\alpha-1)(1-\tau_*)^2}\tau_*^{2n}+o(\tau_*^{2n}),
    \end{aligned}\right.
    \eeqnn
    where $\tau_*= e^{\alpha-\lambda_*}<1$.
    
    \itm[{\rm(3)}] {\rm(Critical case)} When $\lambda_*= \alpha$ and $p_*=1$, we have $F(\nu_0)=0$ and, as $n\to \infty$,
    \beqnn
    \left\{\begin{aligned}
    \lambda_n&=\alpha+\frac{2}{n}-\frac{8}{3\alpha}\cdot\frac{\log n}{n^2}+o\left(\frac{\log n}{n^2}\right), \\
    p_n&=1-\frac{2}{\alpha(e^{\alpha}-1)}\cdot\frac{1}{n^2}+\frac{16}{3\alpha^2(e^{\alpha}-1)}\cdot\frac{\log n}{n^3}+o\left(\frac{\log n}{n^3}\right).
    \end{aligned}\right.
    \eeqnn

    \eitemize
\end{cor1}

\medskip\noindent\textit{Proof of Corollary~\ref{ct-AB}-(1).~}
From the recursion~\eqref{recursion},
\(
u_{n+1}/u_n=e^{\alpha}e^{-\lambda_{n+1}},
\)
hence
\[
u_n=e^{\alpha n}u_0\prod_{i=1}^{n}e^{-\lambda_i},
\quad
F(u_0,v_0)=u_0\prod_{i=1}^{\infty}e^{-\lambda_i}.
\]
Since $\mathbb E(X_n)=\frac{u_n}{\alpha^2(e^\alpha-1)}$, Proposition~\ref{F} gives
\[
F(\nu_0)=\frac{1}{\alpha^2(e^\alpha-1)}F(u_0,v_0)
=\frac{1-p_0}{\lambda_0}\prod_{i=1}^{\infty}e^{-\lambda_i}.
\]

In the supercritical case, Theorem~\ref{AB}-(1) gives
\(v_n\sim\frac{F(u_0,v_0)}{e^\alpha-1}e^{\alpha n}\), 
and \(v_n\lambda_n\to\alpha^2\), so
\(
\lambda_n\sim[F(\nu_0)e^{\alpha n}]^{-1}.
\)
Since
\(
e^\alpha/\Psi(v_i)-1=e^{\lambda_i}-1\sim\lambda_i,
\)
we obtain
\[
P_n=e^{\alpha n}(1+o(1))\sum_{i=n+1}^{\infty}\lambda_i
=\frac{1}{(e^\alpha-1)F(\nu_0)}+o(1).
\]
Since \(P_n\) has a positive limit, \(\sum_{n\ge0}P_n=\infty\), and Theorem~\ref{AB}-(1) gives
\[
u_n=F(u_0,v_0)e^{\alpha n}+\alpha^2+o(1),
\quad
v_n=\frac{F(u_0,v_0)}{e^\alpha-1}e^{\alpha n}+\alpha^2 n+o(n).
\]
Consequently, as \(n\to\infty\),
\beqnn
      \lambda_n = \frac{\alpha^2}{v_n+\alpha} \ar=\ar \frac{1}{F(\nu_0) e^{\alpha n}}\cdot\left[1+\frac{n+o(n)}{F(\nu_0)  e^{\alpha n} }\right]^{-1} \cr
      \ar=\ar
      \frac{1}{F(\nu_0) e^{\alpha n}}\cdot\left[1-\frac{n}{F(\nu_0)  e^{\alpha n}}+o\left(\frac{n}{e^{\alpha n}}\right)\right] \cr
      \ar=\ar
      \frac{1}{F(\nu_0) e^{\alpha n}}-\frac{n}{F(\nu_0)^2 e^{2\alpha n}}+o\left(\frac{n}{e^{2\alpha n}}\right).
\eeqnn

To determine the second term in the expansion of $p_n$, we use
\eqref{lp-recursion} to write
\[
\begin{aligned}
 \frac{p_{n+1}}{\lambda_{n+1}}-\frac{p_n}{\lambda_n}
 &=e^\alpha\frac{1-p_n}{\lambda_n}(1-e^{-\lambda_{n+1}})\\
 &=(1-p_{n+1})\frac{e^{\lambda_{n+1}}-1}{\lambda_{n+1}}.
\end{aligned}
\]
Since $p_n\to0$ and $\lambda_n\to0$, the increments tend to one.
Thus $p_n/\lambda_n\sim n$ and the expansion of $\lambda_n$ gives
$p_n=O(ne^{-\alpha n})$. Consequently,
\[
 (1-p_i)\frac{e^{\lambda_i}-1}{\lambda_i}-1
 =O(p_i+\lambda_i)=O(ie^{-\alpha i}),
\]
so the series defining $C_E$ converges absolutely.
Summing the increments and estimating the tail gives
\[
 \frac{p_n}{\lambda_n}=n+C_E+O(ne^{-\alpha n}).
\]
Multiplying by $\lambda_n=e^{-\alpha n}/F(\nu_0)+O(ne^{-2\alpha n})$ yields
\[
 p_n=\frac{n+C_E}{F(\nu_0)}e^{-\alpha n}
 +O(n^2e^{-2\alpha n}),
\]
which proves the stated expansion.
\qed

\medskip\noindent\textit{Proof of Corollary~\ref{ct-AB}-(2).~}
In the subcritical case we have \(v_\infty=\frac{\alpha^2}{\lambda_*}-\alpha\) and \(\Psi(v_\infty)=e^{\alpha-\lambda_*}\).  
In addition, we see that the sequence \(\{\lambda_n\}\) is non-increasing.
Since 
\[\lim_{n\to\infty}\frac{1-p_{n+1}}{1-p_n}=e^{\alpha-\lambda_*}<1, 
\]
the sequence \(\{1-p_n\}\) decays exponentially. 
Moreover, from
\[
\frac{1}{\lambda_n}=\frac{1}{\lambda_0}+(e^\alpha-1)\sum_{i=0}^{n-1}\frac{1-p_i}{\lambda_i},
\]
we obtain \(\sum_{i=0}^{\infty}\frac{1-p_i}{\lambda_i}<\infty\) and
\[
\lambda_n-\lambda_*=(e^\alpha-1)\lambda_*\lambda_n\sum_{i=n}^\infty\frac{1-p_i}{\lambda_i}\le(e^\alpha-1)\lambda_0\sum_{i=n}^{\infty}(1-p_i),
\]
which shows that \(\lambda_n-\lambda_*\) also decays exponentially.
Consequently \(\sum_{i=0}^{\infty}(\lambda_i-\lambda_*)<\infty\), and
\[
S_{v_\infty}=u_0\prod_{i=1}^{\infty}\frac{\Psi(v_i)}{\Psi(v_\infty)}=u_0\prod_{i=1}^{\infty}e^{\lambda_*-\lambda_i}\in(0,\infty).
\]

By Theorem~\ref{AB}-(2),
\[
v_n=v_\infty-\frac{S_{v_\infty}}{1-\tau_*}\tau_*^n+o(\tau_*^n).
\]
Since \(v_\infty+\alpha=\frac{\alpha^2}{\lambda_*}\), the inverse transformation gives
\[
\lambda_n=\frac{\alpha^2}{v_n+\alpha}
=\lambda_*+J\tau_*^n+o(\tau_*^n),
\quad
J:=\frac{S_{v_\infty}\lambda_*^2}{\alpha^2(1-\tau_*)}.
\]

Hence
\[
Q_n=\tau_*^n\sum_{i=n+1}^{\infty}(e^{\lambda_i-\lambda_*}-1)
=J\frac{\tau_*}{1-\tau_*}\tau_*^{2n}+o(\tau_*^{2n}).
\]
Theorem~\ref{AB}-(2) then yields
\[
u_n=S_{v_\infty}\tau_*^n+S_{v_\infty}J\frac{\tau_*}{1-\tau_*}\tau_*^{2n}+o(\tau_*^{2n}),
\]
\[
v_n=v_\infty-\frac{S_{v_\infty}}{1-\tau_*}\tau_*^n
-\frac{S_{v_\infty}J\tau_*}{(1-\tau_*)(1-\tau_*^2)}\tau_*^{2n}+o(\tau_*^{2n}).
\]

Substituting the \(v_n\) expansion into \(\lambda_n=\alpha^2/(v_n+\alpha)\) gives
\beqnn
\lambda_n\ar=\ar
\lambda_*\left[1-\frac{J}{\lambda_*}\tau_*^n
-\frac{J^2\tau_*}{\lambda_*(1-\tau_*^2)}\tau_*^{2n}+o(\tau_*^{2n})\right]^{-1} \cr
\ar=\ar
\lambda_*+J\tau_*^n
+J^2\left(\frac1{\lambda_*}+\frac{\tau_*}{1-\tau_*^2}\right)\tau_*^{2n}+o(\tau_*^{2n}).
\eeqnn

Finally, from
\[
1-p_n=\frac{\lambda_n-\lambda_{n+1}}{(e^\alpha-1)\lambda_{n+1}}
\]
and the above expansion of \(\lambda_n\), a direct computation gives
\[
p_n=1-\frac{S_{v_\infty}\lambda_*}{\alpha^2(e^\alpha-1)}\tau_*^n
-\frac{S_{v_\infty}^2\lambda_*^2(1-\tau_*+\lambda_*\tau_*)}{\alpha^4(e^\alpha-1)(1-\tau_*)^2}\tau_*^{2n}
+o(\tau_*^{2n}).
\]
\qed

\medskip\noindent\textit{Proof of Corollary~\ref{ct-AB}-(3).~}
In the critical case we have \(\Psi''(0)=1-\frac{2}{\alpha}\) and
\beqnn
u_n\ar=\ar \frac{2}{n^2}-\frac{16}{3\alpha}\cdot\frac{\log n}{n^3}+o\left(\frac{\log n}{n^3}\right),\quad n\to \infty, \cr
v_n\ar=\ar -\frac{2}{n}+\frac{8}{3\alpha}\cdot\frac{\log n}{n^2}+o\left(\frac{\log n}{n^2}\right),\quad n\to\infty.
\eeqnn

Using expression~\eqref{uv-lr}, we compute directly, as \(n\to\infty\),
\beqnn
\lambda_n\ar=\ar\frac{\alpha^2}{v_n+\alpha} =
\alpha^2\cdot\left[\alpha-\frac{2}{n}+\frac{8}{3\alpha}\cdot\frac{\log n}{n^2}+o\left(\frac{\log n}{n^2}\right)\right]^{-1} \cr
\ar=\ar
\alpha\cdot\left[1+\frac{2}{\alpha}\cdot\frac{1}{n}-\frac{8}{3\alpha^2}\cdot\frac{\log n}{n^2}+o\left(\frac{\log n}{n^2}\right)\right] \cr
\ar=\ar
\alpha+\frac{2}{n}-\frac{8}{3\alpha}\cdot\frac{\log n}{n^2}+o\left(\frac{\log n}{n^2}\right),
\eeqnn
and
\[
\begin{aligned}
 1-p_n
 &=\frac{u_n}{(e^\alpha-1)(v_n+\alpha)}\\
 &=\left[\frac{2}{(e^\alpha-1)n^2}
 -\frac{16\log n}{3\alpha(e^\alpha-1)n^3}
 +o\left(\frac{\log n}{n^3}\right)\right]\\
 &\quad\cdot\left[\alpha-\frac{2}{n}
 +\frac{8\log n}{3\alpha n^2}
 +o\left(\frac{\log n}{n^2}\right)\right]^{-1}\\
 &=\left[\frac{2}{\alpha(e^\alpha-1)n^2}
 -\frac{16\log n}{3\alpha^2(e^\alpha-1)n^3}
 +o\left(\frac{\log n}{n^3}\right)\right]\\
 &\quad\cdot\left[1-\frac{2}{\alpha n}
 +o\left(\frac{1}{n}\right)\right]^{-1}\\
 &=\frac{2}{\alpha(e^\alpha-1)n^2}
 -\frac{16\log n}{3\alpha^2(e^\alpha-1)n^3}
 +o\left(\frac{\log n}{n^3}\right).
\end{aligned}
\]
\qed

\subsection{Critical asymptotics for the two families}
\medskip\noindent\textit{Proof of Corollaries~\ref{cor:critical-geo} and~\ref{cor:critical-exp}.~}
For the geometric-type family, Corollary~\ref{th-mixgeoasy0}-(3) gives
\beqnn
1-p_n\ar=\ar\frac{2}{(m-1)^2n^2}-\frac{8(m+1)}{3(m-1)^3}\frac{\log n}{n^3}+o\Big(\frac{\log n}{n^3}\Big), \cr
r_n\ar=\ar1-\frac1m+\frac{2}{mn}-\frac{4(m+1)}{3m(m-1)}\frac{\log n}{n^2}+o\Big(\frac{\log n}{n^2}\Big).
\eeqnn
Since
\[
\mathbb P(X_n\ne0)=1-p_n,\quad
\mathbb P(X_n=k\mid X_n\ne0)=r_n(1-r_n)^{k-1},\quad
\mathbb E(X_n)=\frac{1-p_n}{r_n},
\]
and
\[
\mathbb E(s^{X_n})-1=(1-p_n)\frac{s-1}{1-(1-r_n)s},
\]
substitution gives Corollary~\ref{cor:critical-geo}-(1), (2), (3), (4.1), and (4.2), as in Li and Zhang~\cite{LZAB}.

For the exponential-type family, Corollary~\ref{ct-AB}-(3) gives
\beqnn
1-p_n\ar=\ar\frac{2}{\alpha(e^\alpha-1)n^2}-\frac{16}{3\alpha^2(e^\alpha-1)}\frac{\log n}{n^3}+o\Big(\frac{\log n}{n^3}\Big), \cr
\lambda_n\ar=\ar\alpha+\frac2n-\frac{8}{3\alpha}\frac{\log n}{n^2}+o\Big(\frac{\log n}{n^2}\Big).
\eeqnn
Corollary~\ref{cor:critical-exp}-(1) and (2) are immediate. Also
\[
\mathbb E(X_n)=\frac{1-p_n}{\lambda_n}
=\frac{2}{\alpha^2(e^\alpha-1)n^2}-\frac{16}{3\alpha^3(e^\alpha-1)}\frac{\log n}{n^3}+o\Big(\frac{\log n}{n^3}\Big),
\]
which is Corollary~\ref{cor:critical-exp}-(3). For \(\mu\ge0\),
\[
\begin{aligned}
\mathbb E(e^{-\mu X_n})-1
&=-\frac{\mu}{\lambda_n+\mu}(1-p_n)\\
&=-\frac{2\mu}{\alpha(e^\alpha-1)(\alpha+\mu)n^2}
+\frac{16\mu}{3\alpha^2(e^\alpha-1)(\alpha+\mu)}\frac{\log n}{n^3}+o\Big(\frac{\log n}{n^3}\Big),
\end{aligned}
\]
which is Corollary~\ref{cor:critical-exp}-(4.1). Finally, since
\[
\lambda_n-\alpha=\frac2n-\frac{8}{3\alpha}\frac{\log n}{n^2}+o\Big(\frac{\log n}{n^2}\Big),
\]
we have
\[
\frac{1}{\lambda_n-\alpha}
=\frac{n}{2}\left[1+\frac{4}{3\alpha}\frac{\log n}{n}+o\Big(\frac{\log n}{n}\Big)\right],
\]
and hence
\[
\mathbb E(e^{\alpha X_n})-1=\frac{\alpha(1-p_n)}{\lambda_n-\alpha}
=\frac{1}{(e^\alpha-1)n}-\frac{4}{3\alpha(e^\alpha-1)}\frac{\log n}{n^2}+o\Big(\frac{\log n}{n^2}\Big),
\]
which is Corollary~\ref{cor:critical-exp}-(4.2).
\qed

\section{The subcritical invariant curves}

\setcounter{equation}{0}

In this section, we first prove the existence of the subcritical invariant curves.
Our approach follows the method used by Alsmeyer et al.~\cite[Proposition 4.1]{AHM25+}.
We then derive their asymptotic expansions by analyzing the functional equation~\eqref{sub-AC equ}.

We begin by proving the following proposition, which establishes the existence of a unique function \(h\) satisfying equation~\eqref{sub-AC equ}.

\begin{pro1}\label{pro-sc}
For a given $v\in(a,0)$ and $A\in(-v,-a)$, let $\Psi$ be as in \eqref{assumption_A}.
There exists a unique continuous function \(f: [-A, v] \to [-A, v]\) 
such that \(f(v) = v\), \(f(x)\geq v+\Psi(v)(x-v)>x\) for all \(x \in [-A, v)\), and
\beqlb\label{proequ}
f(f(x)) = f(x) + \Psi(f(x))(f(x) - x), \quad x \in [-A, v].
\eeqlb
Furthermore, the function \(f\) is non-decreasing and \(\Psi(v)\)-Lipschitz continuous.
Moreover, for any solution $(u_n,v_n)_{n\ge0}$ to~\eqref{recursion} with $v_0\in[-A,v)$,
\begin{equation}\label{unique-sc}
\lim_{n \to \infty} v_n
\begin{cases}
>v & \text{if } u_0>f(v_0)-v_0, \\
=v & \text{if } u_0=f(v_0)-v_0, \\
<v & \text{if } u_0<f(v_0)-v_0.
\end{cases}
\end{equation}
\end{pro1}

\bproof
Following Alsmeyer et al.~\cite[Proposition~4.1]{AHM25+}, we start with
the solution of
\[
 f_1'(x)=\Psi(f_1(x)),\quad f_1(v)=v,\quad -A\leq x\leq v.
\]
Since $\Psi$ is positive and non-decreasing, $f_1(x)\leq v$ and
$0<f_1'(x)\leq\Psi(v)<1$. In particular, $f_1$ maps $[-A,v]$ into itself.
We use the iteration in~\cite[Eq.~(4.8)]{AHM25+} on $[-A,v]$ with
$K\geq\max_{-A\leq y\leq v}\{\Psi(y)+(y+A)\Psi'(y)\}$.
The same monotonicity argument gives $f_n(v)=v$ and $f_{n+1}\geq f_n$.
To verify the sharper Lipschitz bound, put $q=\Psi(v)$ and assume
$0\leq f_n'\leq q$, as holds for $n=1$.
Differentiating the iteration and using $x\leq f_n(x)\leq v$ gives
\[
 0\leq (K+1)f_{n+1}'(x)
 \leq q^2+\Psi(f_n(x))+q\bigl(K-\Psi(f_n(x))\bigr)
 \leq (K+1)q,
\]
where the lower bound follows from the choice of $K$.
Thus all $f_n$ are non-decreasing and $q$-Lipschitz.
Their pointwise limit $f$ is also $q$-Lipschitz, and the convergence is uniform
on $[-A,v]$. Passing to the limit gives~\eqref{proequ} and $f(v)=v$.

For $-A\leq x<v$, the Lipschitz bound gives
$v-f(x)\leq\Psi(v)(v-x)$. Since $\Psi(v)<1$, it follows that
$f(x)\geq v+\Psi(v)(x-v)>x$.
Thus $h^*(x):=f(x)-x$ is positive on $[-A,v)$ and vanishes at $v$.
Fix $v_0\in[-A,v)$ and let $(u_n',v_n')$ start from $(h^*(v_0),v_0)$.
By~\eqref{proequ}, $u_n'=h^*(v_n')$ and $v_{n+1}'=f(v_n')\leq v$
for all $n$. Thus $v_n'$ increases to a limit at which $h^*$ vanishes,
since $u_n'=v_{n+1}'-v_n'\to0$. This limit must be $v$.

If $u_0>h^*(v_0)$, monotonicity of~\eqref{recursion} gives
$u_n\geq u_n'$ for all $n\geq0$. Hence
\[
 v_n-v_n'=\sum_{k=0}^{n-1}(u_k-u_k')
 \geq u_0-h^*(v_0)>0,\quad n\geq1.
\]
It follows that $\lim_{n\to\infty}v_n>v$.
If $u_0<h^*(v_0)$, the same comparison gives
$v_n'-v_n\geq h^*(v_0)-u_0>0$ for $n\geq1$, so $\lim_{n\to\infty}v_n<v$.
This proves~\eqref{unique-sc}. Since only one initial value $u_0$ can yield
the limit $v$ for each $v_0$, the function $f$ is unique.
\eproof

We now apply Proposition~\ref{pro-sc} to prove Theorem~\ref{sub AC}.

\medskip\noindent\textit{Proof of Theorem~\ref{sub AC}.~}
Fix $v\in(a,0)$. For each $A\in(-v,-a)$, let $f$ be the function in
Proposition~\ref{pro-sc} and set $h_v^A(x)=f(x)-x$ on $[-A,v]$.
By~\eqref{unique-sc}, the functions $h_v^A$ agree on their common domains.
They therefore define a continuous function $h_v$ on $(a,v]$ satisfying
\eqref{sub-AC equ}. Since $h_v(v)=0$, setting $h_v(x)=0$ for $x>v$
extends $h_v$ continuously to $(a,\infty)$.
For $a<x<y\leq v$, the monotonicity and Lipschitz bound for $f$ give
\[
 (1-\Psi(v))(y-x)\leq h_v(x)-h_v(y)\leq y-x.
\]
Thus $h_v$ is non-increasing and $1$-Lipschitz, with
$0<h_v(x)\leq v-x$ for $x<v$.

For any function satisfying the conditions in part~(1), an orbit starting
on its graph at $v_0<v$ stays on the graph by~\eqref{sub-AC equ}.
Its positions increase to a limit at most $v$, where the function must
vanish. By positivity on $(a,v)$, this limit is $v$.
Hence~\eqref{unique-sc} gives uniqueness and shows that each such orbit
converges to $(0,v)$.
Conversely, if \((u_0,v_0)\in\mathcal U\) then \(v_\infty<0\) and~\eqref{unique-sc} forces \(u_0=h_{v_\infty}(v_0)\).
Consequently,
$\mathcal U$ is the union of the graphs of $h_v$ restricted to $(a,v)$
over all $v\in(a,0)$.
\qed

\medskip\noindent\textit{Proof of Theorem~\ref{thm:subcrit-asymptotics}.~}
For any fixed \(a<v<0\), we have \(\Psi(v)\in(0,1)\).
Let \(f_v(x) = x + h_v(x)\), where \(h_v\) is the function given by Theorem~\ref{sub AC}.
For $a<x<v$, consider the orbit starting at $(h_v(x),x)$.
Since $x\leq v_n\leq v$, the recursion gives
\[
 h_v(x)\Psi(x)^n\leq u_n\leq h_v(x)\Psi(v)^n.
\]
Summing over $n\geq0$ yields
\[
 \frac{h_v(x)}{1-\Psi(x)}\leq v-x=\sum_{n=0}^\infty u_n
 \leq\frac{h_v(x)}{1-\Psi(v)}.
\]
Since $f_v(x)=x+h_v(x)$, this is equivalent to
\begin{equation}\label{eq:endpoint-slope}
 \Psi(x)\leq\frac{v-f_v(x)}{v-x}\leq\Psi(v),\quad a<x<v.
\end{equation}
Letting $x\uparrow v$ gives $f_v'(v-)=\Psi(v)$.
By~\eqref{sub-AC equ}, $f_v$ satisfies
\begin{equation}\label{eq:fe}
f_v(f_v(x)) = f_v(x) + \Psi(f_v(x))(f_v(x)-x),\quad \forall\,x\in(a,v].
\end{equation}
We aim to prove that, as \(x\uparrow v\),
\begin{equation}\label{eq:goal}
f_v(x) = v + \Psi(v) (x-v) + \frac{\Psi(v)\,\Psi'(v)}{\Psi(v)+1}(x-v)^2 + o((x-v)^2).
\end{equation}

Write \(x=v-t\) with \(t>0\), and set
\[
t':=v-f_v(v-t)>0,\quad \Delta(t):=\Psi(v)\,t-t'.
\]
Since \(f_v'(v-)=\Psi(v)\), we have \(\displaystyle\lim_{t\to 0^+}\frac{\Delta(t)}{t}=0\).
Moreover \(t'=\Psi(v)t-\Delta(t)\).

Substituting \(x=v-t\) into \eqref{eq:fe} gives, on the left-hand side,
\[
f_v(f_v(x)) = f_v(v-t') = v-\Psi(v)t'+\Delta(t'),
\]
and on the right-hand side,
\[
f_v(x) + \Psi(f_v(x))(f_v(x)-x) = v-t' + \Psi(v-t')(t-t').
\]
Expand \(\Psi(v-t')\) around \(v\) using \(\Psi\in\mathcal C^2\):
\[
\Psi(v-t') = \Psi(v) - \Psi'(v)t' + \mathrm{o}(t'),\quad t'\to 0^+.
\]
After substitution we obtain
\[
-\Psi(v)t'+\Delta(t') = -t' + \big(\Psi(v) - \Psi'(v)t' + \mathrm{o}(t')\big)(t-t').
\]
Using \(t-t'=(1-\Psi(v))t+\Delta(t)\), a straightforward
simplification gives
\[
\Delta(t') = \Delta(t) + \Psi'(v)\Psi(v)(\Psi(v)-1)\,t^2 + o(t^2),\quad t\to0^+.
\]
Set $K:=\Psi'(v)\Psi(v)(\Psi(v)-1)\leq0$, since $\Psi'(v)\geq0$
and $0<\Psi(v)<1$. Then
\begin{equation}\label{eq:diff}
\Delta(t') - \Delta(t) = K t^2 + \mathrm{o}(t^2),\quad t\to 0^+.
\end{equation}

From \eqref{eq:diff} there exist \(\delta_0>0\) and a constant \(M = |K|+1\) such that
\[
|\Delta(t')-\Delta(t)| \le M t^2 \quad \text{for all } t\in(0,\delta_0].
\]
Pick any \(t_0\in(0,\delta_0)\) and define the sequence
\[
t_{n+1} := v-f_v(v-t_n) = \Psi(v)\,t_n - \Delta(t_n),\quad n\ge 0.
\]
By~\eqref{eq:endpoint-slope} with $x=v-t_n$,
$0<t_{n+1}\leq\Psi(v)t_n$. Thus $t_n\leq\Psi(v)^n t_0\to0$ and
\[
 \sum_{i=0}^\infty t_i^2\leq\frac{t_0^2}{1-\Psi(v)^2}.
\]
Since $\Delta(t_n)\to0$, summing the bound on
$|\Delta(t_{i+1})-\Delta(t_i)|$ gives
\[
 |\Delta(t_0)|\leq M\sum_{i=0}^\infty t_i^2
 \leq\frac{M t_0^2}{1-\Psi(v)^2}.
\]
Therefore \(\Delta(t) = O(t^2)\) as \(t\to 0^+\).

Define
\[
R(x) := \frac{\Delta(v-x)}{(v-x)^2} = \frac{f_v(x)-v-\Psi(v)(x-v)}{(x-v)^2},\quad x<v.
\]
The previous step shows that \(R(x)\) is bounded near \(v\).
For $t=v-x$ and $t'=v-f_v(x)$, equation~\eqref{eq:diff} gives
\[
 R(f_v(x))\frac{t'^2}{t^2}=R(x)+K+o(1),\quad x\uparrow v.
\]
Since $t'/t\to\Psi(v)$ and $R$ is bounded near $v$, we obtain
\begin{equation}\label{eq:Rrelation}
\Psi(v)^2 R(f_v(x)) = R(x) + \Psi(v)(\Psi(v)-1)\Psi'(v) + r(x),
\end{equation}
where \(r(x)\to 0\) as \(x\to v^-\).

Pick \(x_0<v\) sufficiently close to \(v\) and define \(x_{n+1} := f_v(x_n)\).
Then \(x_n\uparrow v\).
From \eqref{eq:Rrelation} we can reverse the relation:
\[
R(x_n) = \Psi(v)^2 R(x_{n+1}) - \Psi(v)(\Psi(v)-1)\Psi'(v) - r(x_n).
\]
Iterating \(n\) times gives
\begin{align}
R(x_0) &= \Psi(v)^{2n} R(x_n) - \Psi(v)(\Psi(v)-1)\Psi'(v)\sum_{i=0}^{n-1} \Psi(v)^{2i} - \sum_{i=0}^{n-1} \Psi(v)^{2i} r(x_i) \notag\\
&=\Psi(v)^{2n} R(x_n)+\Psi(v)(1-\Psi(v))\Psi'(v)\frac{1-\Psi(v)^{2n}}{1-\Psi(v)^2}- \sum_{i=0}^{n-1} \Psi(v)^{2i} r(x_i) \notag\\
&=\Psi(v)^{2n} R(x_n)+\frac{\Psi(v)\Psi'(v)}{\Psi(v)+1}(1-\Psi(v)^{2n})- \sum_{i=0}^{n-1} \Psi(v)^{2i} r(x_i).
\label{eq:iterate}
\end{align}

Because \(R\) is bounded and \(\Psi(v)\in(0,1)\), \(\lim_{n\to\infty} \Psi(v)^{2n} R(x_n) = 0\).
The sequence \(\{r(x_i)\}\) is bounded, so the series \(\sum_{i=0}^{\infty} \Psi(v)^{2i} r(x_i)\) converges absolutely.
Denote its sum by \(S(x_0)\).
Letting \(n\to\infty\) in \eqref{eq:iterate} yields
\[
R(x_0) = \frac{\Psi(v)\Psi'(v)}{\Psi(v)+1} - S(x_0).
\]

It remains to prove \(\lim_{x_0\to v^-} S(x_0)=0\).
Given \(\varepsilon>0\), choose \(\iota\in(0,v-a)\) such that \(|r(x)|<\varepsilon\) for all
\(x\in[v-\iota, v)\).
If \(|x_0-v|<\iota\), then \(|x_n-v|<\iota\) for every \(n\ge 0\) because
\(x_n<v\) and \(x_n\uparrow v\).
Hence
\[
|S(x_0)| \le \sum_{n=0}^{\infty} \Psi(v)^{2n} |r(x_n)|
          < \varepsilon \sum_{n=0}^{\infty} \Psi(v)^{2n}
          = \frac{\varepsilon}{1-\Psi(v)^2}.
\]
Since \(\varepsilon\) is arbitrary, \(\lim_{x_0\to v^-} S(x_0)=0\), and therefore
\[
\lim_{x\to v^-} R(x) = \frac{\Psi(v)\Psi'(v)}{\Psi(v)+1}.
\]

Returning to \(f_v\), we obtain
\[
f_v(x) = v + \Psi(v) (x-v) + \frac{\Psi(v)\Psi'(v)}{\Psi(v)+1}(x-v)^2 + o((x-v)^2), \quad x\uparrow v.
\]
Finally, since \(h_v(x) = f_v(x)-x\), a short calculation gives
\[
h_v(x) = (1-\Psi(v))(v-x) + \frac{\Psi(v)\Psi'(v)}{\Psi(v)+1}(v-x)^2 + o((v-x)^2), \quad x\uparrow v.
\]
\qed

\bigskip

\textbf{Acknowledgements.~} I am grateful to Professor Zenghu Li for raising the problem and for his supervision in the completion of this paper. 
I would like to thank Professor Xinxing Chen for valuable suggestions on this paper. 
I also appreciate the enlightening discussions with Run Zhang.

\textbf{Data Availability Statement.~} Data sharing not applicable to this article as no datasets were generated or analyzed during the current study.

\textbf{Conflict of Interest Statement.~} The author declares no conflict of interest.

\end{document}